\documentclass[11pt]{article}
\usepackage{amsmath,amssymb,amsthm}
\usepackage[margin=1in]{geometry}
\usepackage{hyperref,color}

\newtheorem{theorem}{Theorem}

\newtheorem{corollary}[theorem]{Corollary}

\newtheorem{remark}{Remark}
\newtheorem{conjecture}{Conjecture}

\title{Higher-Order Bochner Problems on the Unit Circle:
Hessenberg--CMV Equivalence and Third-Order Families}
\author{}
\date{}

\begin{document}

\author{Jorge A. Borrego-Morell  \\
\small Universidade Federal do Rio de Janeiro (UFRJ)\\
\small Campus Duque de Caxias Professor Geraldo Cidade\\
\small Rodovia Washington Luiz, 19593, km 104.5\\
\small Santa Cruz da Serra, Duque de Caxias, RJ 25240-005, Brazil\\
\small Corresponding author:
\href{mailto:jborrego@caxias.ufrj.br}{\texttt{jborrego@caxias.ufrj.br}}\\
\small ORCID: \href{https://orcid.org/0000-0001-8871-2739}
{0000-0001-8871-2739}}

\date{}
\maketitle

\begin{abstract}

We establish the equivalence  of the Hessenberg and CMV formulations of
Bochner's problem on the unit circle for normalized quasi-definite
Hermitian Laurent functionals at arbitrary finite order.  For degree-dependent coefficients,
we obtain an explicit order-preserving bijection between the
corresponding admissible differential operators. In the
fixed-coefficient case, both formulations characterize the
Lebesgue functional, and the common differential eigenoperators
are precisely the nonconstant polynomials in the Euler operator,
thereby recovering and extending the nonexistence theorem of
Gr{\"u}nbaum and Vel{\'a}zquez.  We further construct three  
third-order families with common leading coefficient
$z(1-z)(z-c)$, $|c|=1$. The first two arise from point-mass
modifications of the circular hypergeometric and Lebesgue measures
and admit terminating ${}_3F_2$ representations. The third,
corresponding to $c=-1$, is obtained through a quadratic pullback
of the circular hypergeometric measure. By equivalence, these
families admit corresponding CMV realizations with the same
leading coefficient. The degree-dependent Bochner problem on the unit circle thus admits non trivial 
families of odd minimal order in the degree-preserving class, whereas
a common differential eigenoperator for a quasi-definite orthogonal
polynomial system on the real line must have even order.

\end{abstract}

\noindent\textbf{Keywords.}
Orthogonal polynomials on the unit circle, orthogonal Laurent
polynomials, Bochner's problem, Hessenberg and CMV representations,
third-order differential equations, Uvarov modifications.

\noindent\textbf{2020 MSC.}
Primary 42C05. Secondary 33C45, 34M03.

\section{Introduction}
\label{sec:introduction}

The characterization of orthogonal polynomial systems by differential
equations goes back to Bochner \cite{Bochner1929}. From a bispectral
point of view, Bochner's problem asks when the recurrence structure of
an orthogonal polynomial sequence is compatible with a common
differential eigenvalue equation \cite{DuistermaatGrunbaum1986}.
On $\mathbb T=\{z\in\mathbb C:|z|=1\}$, orthogonalizing
$1,z,z^2,\ldots$ gives the ordinary orthogonal polynomials on the
unit circle (OPUC), while orthogonalizing
$1,z^{-1},z,z^{-2},z^2,\ldots$ gives the Laurent orthogonal polynomials.

These two sequences give rise, respectively, to the Hessenberg and CMV
representations of multiplication by $z$. In the positive-definite
case, the associated orthonormal bases yield an upper Hessenberg matrix
on the closed span of the ordinary polynomials and a five-diagonal
unitary matrix on the full $L^2$ space
\cite{CanteroMoralVelazquez2003,SimonOPUC2005}. Imposing a differential
condition on the ordinary or Laurent sequence gives the corresponding
Hessenberg or CMV formulation of Bochner's problem.

Cantero, Moral, and Vel{\'a}zquez established a bijection between the
ordinary and Laurent orthogonal polynomial sequences associated with
a quasi-definite Hermitian Laurent functional $u$
\cite[Proposition~2.2 and Remark~2.2]{CanteroMoralVelazquez2003}.
With $\Phi_n$ and $\chi_n$ monic in their respective monomial
orderings, this bijection is given by
\begin{equation}
  \chi_{2m}(z)=z^{-m}\Phi_{2m}(z),\qquad
  \chi_{2m+1}(z)=z^{-m-1}\Phi_{2m+1}^*(z),\qquad m\geq0,
  \label{eq:intro-hessenberg-cmv-bijection}
\end{equation}
where $\Phi_n^*(z)=z^n\overline{\Phi_n(1/\overline z)}$.
The same authors later established an explicit unitary equivalence
between irreducible unitary Hessenberg matrices and their five-diagonal
counterparts \cite[Theorem~3.8]{CanteroMoralVelazquez2005}.
These classical correspondences naturally raise the question of
whether the two formulations of Bochner's problem are equivalent at
the differential level. One of the main objectives of this paper is
to establish this equivalence at arbitrary finite differential order
for normalized quasi-definite Hermitian Laurent functionals.

The fixed-coefficient problem provides a natural starting point
for the differential comparison, since the restrictions it imposes
on the orthogonal polynomial sequences motivate the passage to
degree-dependent equations. With $D=d/dz$, the fixed differential
operators in the two formulations have the form
\[
  \begin{aligned}
    \mathcal L_{\mathrm H}&=\sum_{j=0}^{r} A_j(z)D^j,
      & A_j&\in\mathbb C[z],\\
    \mathcal L_{\mathrm C}&=\sum_{j=0}^{r} B_j(z)D^j,
      & B_j&\in\mathbb C[z,z^{-1}],
  \end{aligned}
\]
where $r\geq1$, $A_r$ and $B_r$ are nonzero, and all coefficients
are independent of $n$. These forms describe precisely the finite-order
differential operators preserving $\mathbb C[z]$ and
$\mathbb C[z,z^{-1}]$, respectively. The Laurent coefficient class
is the one used in \cite[Eq.~(6)]{GrunbaumVelazquez2017}.
The eigenfunction relations are
\[
  \mathcal L_{\mathrm H}\Phi_n=\lambda_n\Phi_n,\qquad
  \mathcal L_{\mathrm C}\chi_n=\lambda_n^{\mathrm C}\chi_n .
\]
For normalized $u$, Theorem~\ref{thm:fixed-operator-rigidity}
shows that, in either
formulation, a common differential eigenoperator of positive order
exists if and only if $u$ is the normalized Lebesgue functional
$u(z^k)=\delta_{k0}$, $k\in\mathbb Z$. The admissible eigenoperators
of positive order are precisely the nonconstant polynomials in the
Euler operator $E=zD$. The characterization holds when the eigenfunction
condition is imposed only for sufficiently large indices and requires
neither positivity nor nonresonance of the eigenvalues.

In the positive-definite CMV setting, this recovers the nonexistence
result of Gr{\"u}nbaum and Vel{\'a}zquez
\cite[Corollary~6.6]{GrunbaumVelazquez2017}. Their more general theorem
allows the image of each Laurent basis polynomial of sufficiently
large index to lie in the span of that polynomial and its two neighbors
\cite[Theorem~6.5]{GrunbaumVelazquez2017}. In the Hessenberg setting,
our result extends the second-order observation of Cachafeiro and
Su{\'a}rez to arbitrary finite order \cite[p.~405]{CachafeiroSuarez1997}.
Nontrivial CMV bispectral examples involving differential--reflection
operators were obtained by Vinet and Zhedanov \cite{VinetZhedanovCMV2026}.

Since the fixed-coefficient problem singles out the normalized
Lebesgue functional, we seek nontrivial families within the scalar
differential setting by allowing the lower-order coefficients to
depend on $n$ while retaining a common leading coefficient. In the
Hessenberg formulation, the resulting equations take the form
\begin{equation}
  A_r(z)\Phi_n^{(r)}(z)+
  \sum_{j=0}^{r-1} A_j(z,n)\Phi_n^{(j)}(z)=0,\qquad n\geq N_0,
  \label{eq:intro-higher-order}
\end{equation}
where $N_0\geq1$, $A_r\not\equiv0$ is independent of $n$,
$\deg A_r\leq r$, and $\deg_z A_j(z,n)\leq j$ for $0\leq j<r$.
Theorem~\ref{thm:hessenberg-cmv-equivalence} uses
\eqref{eq:intro-hessenberg-cmv-bijection} to give an explicit
order-preserving bijection between the degree-preserving differential
class and the corresponding Laurent differential class at each index.
It also determines when a Laurent monomial normalization of the
odd-indexed CMV equations retains the leading coefficient $A_r$.

The problem \eqref{eq:intro-higher-order} has a classical antecedent
in the semiclassical setting \cite{Shohat1939}. Related characterization
problems for OPUC were studied in
\cite{MarcellanMaroni1991,CachafeiroSuarez1997}. The case $r=2$ was
investigated in \cite{BorregoSriRanga2017} and classified for the
canonical leading coefficients $1$, $z$, $z(1-z)$, and $z^2$
in \cite{BorregoMorell2026}. All positive measures in that
classification are absolutely continuous. Further differential
descriptions of OPUC involve spectral transformations, ladder
operators, semiclassical methods, and generalized orthogonality
\cite{IsmailWitte2001,BranquinhoRebocho2009,BraccialiSilvaRanga2015,
GarzaGarzaHuertas2020,BraccialiRampazziRibeiro2023,
BraccialiRampazziRibeiro2026,BranquinhoFoulquieRampazzi2026,
Zagorodnyuk2020}.

In the classical Bochner--Krall problem on the real line, positivity
and infinite support force a common differential eigenoperator to
have even order \cite{Krall1938,KwonLittlejohnYoo1994,
BergkvistRullgardShapiro2004}. Adding point masses to classical
measures is a standard way to construct higher-order systems in that
setting \cite{Krall1940,EverittKwonLittlejohnWellman2001,
HorozovShapiroTater2025}. For the degree-dependent problem on the
unit circle, order three is the first case beyond the second-order
classification. This raises the question of which third-order families
can arise from measures with point masses or from absolutely continuous
measures.

We construct three families satisfying third-order equations with
leading coefficient
\begin{equation}
  A_3(z)=z(1-z)(z-c),\qquad c\in\mathbb T\setminus\{1\}.
  \label{eq:intro-third-order-configuration}
\end{equation}
The first two arise from Uvarov modifications of the circular
hypergeometric measure $\nu_q$ with $q\ne0$ and of its Lebesgue
specialization $\nu_0$, respectively, by adding a positive point
mass at $1$ and renormalizing \cite{Askey1982,SriRanga2010,Uvarov1969}.
Both point-mass families have terminating \({}_3F_2\) representations
and admit this leading coefficient for every
$c\in\mathbb T\setminus\{1\}$. More generally, they admit every
nonzero multiple of $z(1-z)$ of degree at most three as a common
leading coefficient, including $z^2(1-z)$. The third family is
obtained by a quadratic pullback of $\nu_q$ with $q\ne0$ under
$z\mapsto z^2$. It is absolutely continuous and corresponds to $c=-1$.

For each fixed choice of parameters, all three families have \emph{ minimal
order three} in the degree-preserving class for all sufficiently large
degrees. The corresponding normalized CMV equations retain the
leading coefficient in \eqref{eq:intro-third-order-configuration}
and have the same minimal order in their Laurent classes.

For the canonical coefficient $z(1-z)$, the second-order classification
also includes the Poisson-kernel measures $\mu_a$, $0<|a|<1$
\cite[Theorem~2.3]{BorregoMorell2026}. Computations for the perturbation $(\mu_a+M\delta_1)/(1+M)$,
with $M>0$, suggest that the minimal differential order in the
degree-preserving class is four for every $n\geq9$.

The classification of positive orthogonality measures for the
distinct-zero configuration \eqref{eq:intro-third-order-configuration}
remains open.  The leading coefficient $z^2(1-z)$, with its double zero at the
origin, motivates the following conjecture on orthogonality measures
with a single point mass. The conjecture addresses a special case
of the full classification problem.

\begin{conjecture}[Third-order point-mass families]
Let $M>0$.

\begin{enumerate}
\item[(i)] Let $\nu$ be an absolutely continuous probability measure
on $\mathbb T$. Suppose that the monic OPUC of
\[
  \mu=\frac{\nu+M\delta_1}{1+M}
\]
satisfy \eqref{eq:intro-higher-order} with $r=3$ and
$A_3(z)=z^2(1-z)$. Then $\nu=\nu_q$ for some $q$ with
$\operatorname{Re}q>-\tfrac12$, with $q=0$ corresponding to
normalized Lebesgue measure.

\item[(ii)] Fix $q\ne0$ with $\operatorname{Re}q>-\tfrac12$
and $\zeta\in\mathbb T\setminus\{1\}$. Let
$\Psi_{n,\zeta}^{(q,M)}$ be the monic OPUC of
\[
  \mu_{q,M;\zeta}=\frac{\nu_q+M\delta_\zeta}{1+M}.
\]
Then there exists $N=N(q,M,\zeta)$ such that
\[
  \operatorname{ord}_{\mathrm{dp}}
  \bigl(\Psi_{n,\zeta}^{(q,M)}\bigr)\geq4,
  \qquad n\geq N.
\]
\end{enumerate}
\end{conjecture}

Subsection~\ref{subsec:differential-framework} introduces the
differential framework, and Subsections~\ref{subsec:results-rigidity}
and~\ref{subsec:results-third-order} state the main results.
Sections~\ref{1} and \ref{sec:proof-fixed-operator-rigidity}
contain the proofs of the degree-dependent and fixed-operator
equivalences, respectively. The point-mass constructions are proved
in Sections~\ref{sec:proof-third-order-family}
and \ref{sec:proof_thm:lebesgue-mass-third-order}.
Section~\ref{sec:proof_thm:third-order-distinct-circle-roots} treats
the distinct-zero configuration and the quadratic pullback.

\subsection{General notation and differential framework}
\label{subsec:differential-framework}

Let $\mathbb T=\{z\in\mathbb C:|z|=1\}$ and
$\mathcal R=\mathbb C[z,z^{-1}]$. We denote by $m_{\mathbb T}$
the normalized Lebesgue measure on $\mathbb T$, so that
$dm_{\mathbb T}(e^{i\theta})=d\theta/(2\pi)$.
Unless otherwise indicated, $\mu$ denotes a positive
probability measure of infinite support on $\mathbb T$.
Its associated Laurent moment functional is
\[
  u_\mu(f)=\int_{\mathbb T}f(z)\,d\mu(z),
  \qquad f\in\mathcal R.
\]
In particular, $u_{m_{\mathbb T}}$ denotes the normalized
Lebesgue functional.

More generally, let $u$ be a normalized Hermitian linear
functional on $\mathcal R$, that is,
\[
  u(1)=1,\qquad
  c_{-k}=\overline{c_k},\qquad c_k=u(z^k),
  \quad k\in\mathbb Z.
\]
For $f\in\mathcal R$, put
\[
  f^\dagger(z)=\overline{f(1/\overline z)}.
\]
The associated Hermitian form is
\[
  [f,g]_u=u(f^\dagger g),\qquad f,g\in\mathcal R.
\]
We assume that $u$ is quasi-definite. Since
$[z^j,z^k]_u=u(z^{k-j})=c_{k-j}$, this means that
\begin{equation}
  \det\bigl(c_{k-j}\bigr)_{j,k=0}^{N}\ne0,
  \qquad N\geq0.
  \label{eq:results-quasi-definiteness}
\end{equation}

Quasi-definiteness guarantees the existence and uniqueness of a sequence
of monic orthogonal polynomials $\{\Phi_n\}_{n\geq0}$, characterized by
$\deg\Phi_n=n$ and
\begin{equation}
  u(z^{-k}\Phi_n)=0,\qquad 0\leq k<n.
  \label{eq:results-opuc-orthogonality}
\end{equation}
The orthogonality constants $h_n=[\Phi_n,\Phi_n]_u$ are nonzero.
In the positive-definite case $u=u_\mu$, we have
\[
  [f,g]_{u_\mu}
  =\int_{\mathbb T}\overline{f(z)}g(z)\,d\mu(z),
  \qquad f,g\in\mathcal R,
\]
and hence $h_n=\|\Phi_n\|_{L^2(\mu)}^2>0$.

Writing $\Phi_n^*(z)=z^n\Phi_n^\dagger(z)$, the Szeg\H{o}
recurrence relations in the quasi-definite setting are
\begin{equation}
  \begin{aligned}
    \Phi_{n+1}(z)
      &=z\Phi_n(z)-\overline{\alpha_n}\Phi_n^*(z),\\
    \Phi_{n+1}^*(z)
      &=\Phi_n^*(z)-\alpha_n z\Phi_n(z),
  \end{aligned}
  \qquad n\geq0,
  \label{eq:results-szego-recurrence}
\end{equation}
where $\Phi_0=\Phi_0^*=1$ and
\begin{equation}
  \alpha_n=-\overline{\Phi_{n+1}(0)},\qquad
  |\alpha_n|\ne1,\qquad
  h_{n+1}=(1-|\alpha_n|^2)h_n.
  \label{eq:results-verblunsky}
\end{equation}
In the positive-definite case, $|\alpha_n|<1$, and the
sequence of Verblunsky coefficients $\{\alpha_n\}_{n\geq0}$
determines $\mu$ uniquely.
We refer to \cite{Szego1975,SimonOPUC2005} for the
positive-definite theory and to
\cite{CanteroMoralVelazquez2003} for the quasi-definite
setting.

In accordance with \eqref{eq:intro-hessenberg-cmv-bijection},
define the invertible transformations $T_n$ on $\mathcal R$ by
\[
  T_{2m}f(z)=z^{-m}f(z),\qquad
  T_{2m+1}f(z)=z^mf^\dagger(z),
  \qquad m\geq0.
\]
The former is linear and the latter conjugate-linear.
The corresponding monic Laurent orthogonal polynomial sequence
is given by $\chi_n=T_n\Phi_n$. Here monicity means that the
coefficient of $z^{k_n}$ is one, where
\[
  k_{2m}=m,\qquad k_{2m+1}=-m-1,
\]
in accordance with the ordering
$1,z^{-1},z,z^{-2},z^2,\ldots$.

Let $\mathcal P_k$ denote the space of complex polynomials of
degree at most $k$, let $D=d/dz$, and let $E=zD$ denote the
Euler operator. We define the falling factorial by
$x^{\underline{k}}=x(x-1)\cdots(x-k+1)$, with
$x^{\underline{0}}=1$.

For the degree-dependent formulation, we introduce the
differential class
\begin{equation}
  \mathcal D_r=
  \left\{
    \sum_{j=0}^r A_j(z)D^j:
    A_j\in\mathbb C[z],\quad \deg A_j\leq j
  \right\},
  \qquad r\geq0.
  \label{eq:results-differential-class}
\end{equation}
Since every operator in $\mathcal D_r$ leaves each
$\mathcal P_k$ invariant, we shall refer to
\eqref{eq:results-differential-class} as the degree-preserving
differential class of order at most $r$.

For $r\geq1$, consider differential operators of the form
\[
  L_n=A_r(z)D^r
      +\sum_{j=1}^{r-1}A_j(z,n)D^j
      +A_0(n)
  \in\mathcal D_r,
\]
where $A_r\not\equiv0$ is independent of $n$. The coefficients
$A_j(z,n)$ for $1\leq j<r$ and the scalar zeroth-order
coefficient $A_0(n)$ may depend on $n$. The associated
degree-dependent differential problem is
\begin{equation}
  L_n\Phi_n=0,\qquad n\geq N_0,
  \label{eq:results-varying-problem}
\end{equation}
for some integer $N_0\geq1$. For $r=2$, equations of the form
\eqref{eq:results-varying-problem} with fixed leading coefficient
$A_2(z)=z$ or $A_2(z)=z(1-z)$ were studied in
\cite[Eq.~(1.16)]{BorregoSriRanga2017}. The classification for
the four canonical choices of $A_2$ is given in
\cite{BorregoMorell2026}.

Fix $n\geq0$. To express an equation $Lf=h$ in the CMV
formulation, we apply $T_n$ to both sides. The operator
$\widetilde L$ representing $L$ must therefore satisfy
\[
  \widetilde L(T_nf)=T_n(Lf),\qquad f\in\mathcal R.
\]
For $L\in\mathcal D_r$ and $f\in\mathcal P_n$, both sides
lie in the same Laurent space $T_n(\mathcal P_n)$, since
$L$ maps $\mathcal P_n$ into itself. The invertibility of
$T_n$ determines $\widetilde L$ uniquely as $T_nLT_n^{-1}$.
We thus define the Laurent analogue of $\mathcal D_r$ at
index $n$ by
\[
  \mathcal C_{r,n}
  :=\{T_nLT_n^{-1}:L\in\mathcal D_r\}.
\]

In particular, taking $f=\Phi_n$ and using
$\chi_n=T_n\Phi_n$ gives
\begin{equation}
  L\Phi_n=0
  \quad\Longleftrightarrow\quad
  (T_nLT_n^{-1})\chi_n=0.
  \label{eq:results-cmv-annihilation}
\end{equation}

To describe the class $\mathcal C_{r,n}$  explicitly, we compute the conjugation
of each summand $A_j(z)D^j$ of $L$. On a Laurent
monomial $z^\ell$, $\ell\in\mathbb Z$, the inverse transformations
act by
\[
  T_{2m}^{-1}(z^\ell)=z^{\ell+m},
  \qquad
  T_{2m+1}^{-1}(z^\ell)=z^{m-\ell}.
\]
Applying $A_j(z)D^j$ to these monomials and then applying $T_n$
gives, since $Ez^\ell=\ell z^\ell$,
\[
  \begin{aligned}
    T_{2m}\bigl(A_j(z)D^j\bigr)T_{2m}^{-1}
      &=z^{-j}A_j(z)(E+m)^{\underline{j}},\\
    T_{2m+1}\bigl(A_j(z)D^j\bigr)T_{2m+1}^{-1}
      &=z^j A_j^\dagger(z)(m-E)^{\underline{j}}.
  \end{aligned}
\]
Since $T_{2m+1}f=(T_{2m}f)^\dagger$, the odd identity uses
the substar conjugation described in
\cite[p.~5838]{GrunbaumVelazquez2017}.

Write $A_j(z)=\sum_{s=0}^j a_{j,s}z^s$. The coefficient
$a_{j,s}$ appears with $z^{-k}$ in the even formula, and
$\overline{a_{j,s}}$ appears with $z^k$ in the odd formula,
with $k=j-s$. Thus, for fixed $k$, the contributing indices
are $j=k,\ldots,r$. The scalar identity
\[
  t^{\underline{j}}
  =t^{\underline{k}}(t-k)^{\underline{j-k}}
\]
exhibits the common factor $t^{\underline{k}}$. The remaining
polynomials $(t-k)^{\underline{j-k}}$, $j=k,\ldots,r$, form a
basis of $\mathcal P_{r-k}$ because they are monic of successive
degrees $0,\ldots,r-k$. Each coefficient $a_{j,s}$ can be
chosen freely and contributes to a single value of $k$.
Moreover, composition with either $t\mapsto t+m$ or
$t\mapsto m-t$ is a bijection of $\mathcal P_{r-k}$.
Consequently,
\[
  \begin{aligned}
    \mathcal C_{r,2m}
      &=\left\{
        \sum_{k=0}^r z^{-k}(E+m)^{\underline{k}}P_k(E)
        :\ P_k\in\mathcal P_{r-k}
      \right\},\\
    \mathcal C_{r,2m+1}
      &=\left\{
        \sum_{k=0}^r z^k(m-E)^{\underline{k}}P_k(E)
        :\ P_k\in\mathcal P_{r-k}
      \right\}.
  \end{aligned}
\]

For a nonzero polynomial $P$, define
\[
  \operatorname{ord}_{\mathrm{dp}}(P)
  =
  \min\left\{
    r\geq1:\ \exists\,0\ne L\in\mathcal D_r
    \text{ such that }LP=0
  \right\}.
\]
This minimum exists since a sufficiently high derivative
annihilates $P$. We say that $P$ is genuinely of order three
in the degree-preserving class if
$\operatorname{ord}_{\mathrm{dp}}(P)=3$.

At the level of polynomial families, a sequence satisfying
\eqref{eq:results-varying-problem} with $r=3$ is said to be
genuinely third-order if there is no sequence of nonzero
operators $L_n\in\mathcal D_2$ such that $L_n\Phi_n=0$
for every sufficiently large $n$, even when their leading
coefficients are allowed to depend on $n$. Equivalently,
$\operatorname{ord}_{\mathrm{dp}}(\Phi_n)=3$ for arbitrarily
large $n$.

\subsection{Hessenberg--CMV differential equivalence}
\label{subsec:results-rigidity}

In the Hessenberg formulation of Bochner's problem, one seeks
a differential equation for the ordinary orthogonal polynomial
$\Phi_n$ with an operator in $\mathcal D_r$. The CMV formulation
poses the corresponding problem for the Laurent orthogonal
polynomial $\chi_n=T_n\Phi_n$ with an operator in
$\mathcal C_{r,n}$. We first study the degree-dependent case,
in which the operator may be chosen separately for each $n$.

\begin{theorem}[Equivalence of the degree-dependent formulations]
\label{thm:hessenberg-cmv-equivalence}
Let $u$ be a normalized quasi-definite Hermitian Laurent
functional, and let $\{\Phi_n\}_{n\geq0}$ and
$\{\chi_n\}_{n\geq0}$ denote its associated ordinary and
Laurent orthogonal polynomial sequences, respectively.
Fix an integer $r\geq1$.

\begin{enumerate}
\item[(i)] \emph{Conjugation and equivalence of equations.}
For each fixed $n\geq0$, the map
\[
  \mathcal D_r\longrightarrow\mathcal C_{r,n},
  \qquad L\longmapsto T_nLT_n^{-1},
\]
is an order-preserving bijection. As a map on operators, it is
complex-linear for even $n$ and conjugate-linear for odd $n$.
For either parity, the operator $T_nLT_n^{-1}$ acts
complex-linearly on $\mathcal R$.

For a family $(L_n)_{n\geq0}$, write
$\widetilde L_n=T_nL_nT_n^{-1}$. Then
\eqref{eq:results-cmv-annihilation} gives
\[
  L_n\Phi_n=0
  \quad\Longleftrightarrow\quad
  \widetilde L_n\chi_n=0.
\]

\item[(ii)] \emph{Leading coefficient under conjugation.}
Suppose that the operators $L_n$ have order $r$ and share a
nonzero leading coefficient $A_r(z)$ independent of $n$. Put
\[
  A_r^\sharp(z)=(-1)^rz^{2r}A_r^\dagger(z).
\]
The leading coefficient of $\widetilde L_n$ is
\[
  \widetilde A_r(z,n)=
  \begin{cases}
    A_r(z), & n=2m,\\
    A_r^\sharp(z), & n=2m+1.
  \end{cases}
\]

\item[(iii)] \emph{Normalization to the common coefficient
$A_rA_r^\sharp$.}
Under the hypotheses of \textup{(ii)}, set
\[
  \widehat L_{2m}=A_r^\sharp\widetilde L_{2m},
  \qquad
  \widehat L_{2m+1}=A_r\widetilde L_{2m+1}.
\]
These operators define equivalent Laurent differential equations
with common leading coefficient $A_rA_r^\sharp$. They belong to
$A_r^\sharp\mathcal C_{r,2m}$ and $A_r\mathcal C_{r,2m+1}$,
respectively.

\item[(iv)] \emph{Normalization to the original coefficient $A_r$.}
Under the hypotheses of \textup{(ii)}, the coefficient $A_r$
can be recovered by multiplying the odd-indexed equations by a
nonzero Laurent monomial if and only if the multiset of nonzero
zeros of $A_r$ is invariant under
$\zeta\mapsto1/\overline\zeta$. In this case, $A_r^\sharp=\eta A_r$,
where
\[
  \eta(z)=\gamma z^\ell,\qquad
  \gamma\in\mathbb C\setminus\{0\},\quad \ell\in\mathbb Z.
\]
The normalization is
\[
  \widehat L_{2m}=\widetilde L_{2m},
  \qquad
  \widehat L_{2m+1}=\eta^{-1}\widetilde L_{2m+1},
\]
with corresponding classes $\mathcal C_{r,2m}$ and
$\eta^{-1}\mathcal C_{r,2m+1}$. In particular, this normalization
is possible whenever all zeros of $A_r$ belong to
$\{0\}\cup\mathbb T$.

\item[(v)] \emph{Order and solution spaces under normalization.}
In each of \textup{(iii)} and \textup{(iv)}, multiplication by the
prescribed nonzero Laurent factor preserves differential order
and the Laurent polynomial solution space. The normalized
correspondence is a bijection onto the indicated scaled Laurent
differential class.
\end{enumerate}
\end{theorem}

Since the transformations $T_n$ depend on the index,
the preceding correspondence does not by itself establish
the equivalence of the common-eigenoperator conditions.
The following theorem completely characterizes the
fixed-coefficient case, without imposing a priori degree
bounds on the differential coefficients.

\begin{theorem}[Equivalence and nonexistence for fixed
differential operators]
\label{thm:fixed-operator-rigidity}
Let $u$ be a normalized quasi-definite Hermitian Laurent
functional, and let $\{\Phi_n\}_{n\geq0}$ and
$\{\chi_n\}_{n\geq0}$ denote its associated ordinary and
Laurent orthogonal polynomial sequences, respectively.

For every integer $r\geq1$, the following conditions are
equivalent:
\begin{enumerate}
\item[(a)] There exists a differential operator
\begin{equation}
  \mathcal L_{\mathrm H}
    =\sum_{j=0}^{r}A_j(z)D^j,
  \qquad A_j\in\mathbb C[z],\quad A_r\not\equiv0,
  \label{eq:results-fixed-operator}
\end{equation}
whose coefficients are independent of $n$, such that
\begin{equation}
  \mathcal L_{\mathrm H}\Phi_n=\lambda_n\Phi_n,
  \qquad n\geq N_{\mathrm H},
  \label{eq:results-fixed-eigenvalue}
\end{equation}
for some integer $N_{\mathrm H}\geq0$ and
$\lambda_n\in\mathbb C$.

\item[(b)] There exists a differential operator
\[
  \mathcal L_{\mathrm C}
    =\sum_{j=0}^{r}B_j(z)D^j,
  \qquad B_j\in\mathcal R,\quad B_r\not\equiv0,
\]
whose coefficients are independent of $n$, such that
\[
  \mathcal L_{\mathrm C}\chi_n=\lambda_n^{\mathrm C}\chi_n,
  \qquad n\geq N_{\mathrm C},
\]
for some integer $N_{\mathrm C}\geq0$ and
$\lambda_n^{\mathrm C}\in\mathbb C$.

\item[(c)] The functional $u$ is the normalized Lebesgue
functional, so that
\[
  u=u_{m_{\mathbb T}},\qquad
  u_{m_{\mathbb T}}(z^k)=\delta_{k0},
  \quad k\in\mathbb Z.
\]
\end{enumerate}

When these equivalent conditions hold,
\begin{equation}
  \begin{aligned}
    \Phi_n(z)&=z^n,\qquad n\geq0,\\
    \chi_{2m}(z)&=z^m,\qquad
    \chi_{2m+1}(z)=z^{-m-1},\qquad m\geq0.
  \end{aligned}
  \label{eq:results-rigidity-conclusion}
\end{equation}
Moreover, the common differential eigenoperators of order $r$
are precisely
\[
  \mathcal L_{\mathrm H}=p_{\mathrm H}(E),
  \qquad
  \mathcal L_{\mathrm C}=p_{\mathrm C}(E),
\]
where $p_{\mathrm H},p_{\mathrm C}\in\mathbb C[t]$ are
polynomials of degree $r$. Equivalently,
\[
  A_j(z)=a_jz^j,\qquad B_j(z)=b_jz^j,
  \qquad 0\leq j\leq r,
\]
for constants $a_j,b_j\in\mathbb C$, with $a_r,b_r\ne0$ and
\[
  p_{\mathrm H}(t)=\sum_{j=0}^r a_jt^{\underline j},
  \qquad
  p_{\mathrm C}(t)=\sum_{j=0}^r b_jt^{\underline j}.
\]
Both eigenfunction relations therefore hold at every index,
with eigenvalues
\begin{equation}
  \lambda_n=p_{\mathrm H}(n),\qquad
  \lambda_{2m}^{\mathrm C}=p_{\mathrm C}(m),\qquad
  \lambda_{2m+1}^{\mathrm C}=p_{\mathrm C}(-m-1),
  \qquad n,m\geq0.
  \label{eq:results-rigidity-spectrum}
\end{equation}
\end{theorem}

Theorem~\ref{thm:fixed-operator-rigidity} requires neither
positivity nor the existence of a representing measure for
$u$. No self-adjointness, reality of the eigenvalues, or
nonresonance condition is assumed. Furthermore, the conclusion
determines the orthogonal polynomials in every degree, including
those for which the eigenfunction conditions were not imposed.

Since finite signed Borel measures on $\mathbb T$ are uniquely
determined by their Laurent moments, we obtain the following
consequence.

\begin{corollary}
\label{cor:fixed-operator-nonexistence}
Let $\mu$ be a finite real signed Borel measure on $\mathbb T$,
normalized by $\mu(\mathbb T)=1$, whose Laurent moment
functional is quasi-definite. If $\mu\ne m_{\mathbb T}$,
neither its ordinary nor its Laurent orthogonal polynomial
sequence can consist of eigenfunctions of a common positive-order
differential operator with polynomial or Laurent polynomial
coefficients, respectively, even when the eigenfunction condition
is imposed only in sufficiently large degrees.
\end{corollary}

For a positive-definite functional $u=u_\mu$,
Theorem~\ref{thm:hessenberg-cmv-equivalence} gives a Laurent
polynomial formulation of the second-order classification in
\cite[Theorem~2.3 and Remark~2.4]{BorregoMorell2026}.
Indeed, for the canonical leading coefficients
\[
  A_2(z)\in\{1,z,z(1-z),z^2\},
\]
the respective normalizing Laurent units for the odd-indexed
equations are
\[
  z^{-4},\qquad z^{-2},\qquad -z^{-1},\qquad 1.
\]
Consequently, the classification in \cite{BorregoMorell2026}
transfers to the CMV formulation with the same leading
coefficients, within the corresponding Laurent differential
classes.

This equivalence also clarifies the relationship between that
classification and the CMV bispectrality of Jacobi OPUC
established by Vinet and Zhedanov in
\cite{VinetZhedanovCMV2026}. The Jacobi weight considered
there is proportional to
\[
  (1-\cos\theta)^{\alpha+1/2}
  (1+\cos\theta)^{\beta+1/2},
  \qquad \alpha,\beta>-1.
\]
For $\beta=-\tfrac12$, set $q=\alpha+\tfrac12>-\tfrac12$.
The normalized Jacobi measure then coincides with the circular
hypergeometric measure $\nu_q$ of \cite{BorregoMorell2026}.
We denote its degree-$n$ monic orthogonal polynomial by $P_n^{(q)}$.
The case $\alpha=-\tfrac12$ follows by the rotation $z\mapsto-z$.

The polynomials $P_n^{(q)}$ satisfy $L_nP_n^{(q)}=0$, where
\[
  L_n=z(1-z)D^2
      +\bigl[1-n-q-(q+2-n)z\bigr]D+A_0(n),
  \qquad A_0(n)=n(q+1).
\]
Vinet and Zhedanov use the differential--reflection operator
\[
  K_q=E+\frac{qz}{1-z}(R-I),
  \qquad Rf(z)=f(z^{-1}),
\]
where $I$ denotes the identity operator. Set $\chi_n=T_nP_n^{(q)}$.
Since their Laurent ordering is opposite to ours and
$P_n^{(q)}$ has real coefficients, their monic Laurent
polynomials are $\psi_n=R\chi_n$. They satisfy
\[
  K_q\psi_n=\kappa_n\psi_n,\qquad
  \kappa_{2m}=-m,\qquad
  \kappa_{2m+1}=m+q+1.
\]
For $q=0$, we have $\nu_0=m_{\mathbb T}$,
$P_n^{(0)}(z)=z^n$, and $K_0=E$. The eigenvalue equation then
follows directly from $E(z^k)=kz^k$.

For $q\ne0$, eliminating the reflected function from this
eigenvalue equation and its reflection, using $RE=-ER$,
gives the scalar second-order equation
$G_n\psi_n=0$, where
\[
  G_n=(1-z)E^2-[q(1+z)+1]E
       -\kappa_n\big[(\kappa_n-q)(1-z)-1\big].
\]
A direct calculation shows that
\[
  -RG_nR=
  \begin{cases}
    T_nL_nT_n^{-1}, & n=2m,\\[1mm]
    -z^{-1}T_nL_nT_n^{-1}, & n=2m+1.
  \end{cases}
\]

Thus the scalar differential equation obtained from the Dunkl-type
eigenvalue problem is precisely the normalized Laurent differential
equation furnished by Theorem~\ref{thm:hessenberg-cmv-equivalence}.
For $q\ne0$, the reflection term in $K_q$ and the $n$-dependent
multiplication term $\kappa_n(\kappa_n-q)z$ in $G_n$ explain why
these equations are compatible with
Theorem~\ref{thm:fixed-operator-rigidity}, which concerns fixed
scalar differential operators.

\subsection{Three third-order families and their minimal differential order}
\label{subsec:results-third-order}

We measure the order of an annihilator in the classes $\mathcal D_r$
in the Hessenberg formulation and in the corresponding classes
$\mathcal C_{r,n}$ in the CMV formulation. When the CMV leading
coefficient is normalized, we use the same multiplier at every
order under comparison.

For $a\in\mathbb C$ and $k\in\mathbb Z_{\geq0}$, write
$(a)_0=1$ and $(a)_k=a(a+1)\cdots(a+k-1)$ for $k\geq1$.
Let $q\in\mathbb C$ satisfy $s=\operatorname{Re}q>-\tfrac12$,
and put $d=2s+1$. The circular hypergeometric probability
measure $d\nu_q=w_q\,dm_{\mathbb T}$ is given by
\begin{equation}
  w_q(e^{i\theta})
    =c_q e^{(\pi-\theta)\operatorname{Im}q}
          |1-e^{i\theta}|^{2s},
  \qquad c_q=\frac{|\Gamma(q+1)|^2}{\Gamma(d)},
  \qquad 0<\theta<2\pi .
  \label{eq:results-circular-hypergeometric-measure}
\end{equation}
Its monic orthogonal polynomials $P_n=P_n^{(q)}$ are
\begin{equation}
  P_n(z)=\frac{1}{(q+1)_n}
     \sum_{k=0}^{n}\binom{n}{k}
     (\overline q)_{n-k}(q+1)_k z^k,\qquad n\geq0 .
  \label{eq:results-circular-hypergeometric-polynomials}
\end{equation}
We shall use the formulas
\begin{equation}
  P_n(1)=\frac{(d)_n}{(q+1)_n},\qquad
  h_n(q):=\|P_n\|_{L^2(\nu_q)}^2
        =\frac{n!(d)_n}{|(q+1)_n|^2}.
  \label{eq:results-base-norm-value}
\end{equation}
For this family, see \cite{SriRanga2010,BorregoMorell2026}.
In particular, $\nu_0=m_{\mathbb T}$ and $P_n^{(0)}(z)=z^n$.

Let $\delta_\zeta$ denote the unit point mass at $\zeta$.
For $M>0$, consider the Uvarov modification \cite{Uvarov1969}
\begin{equation}
  \mu_{q,M}=\frac{\nu_q+M\delta_1}{1+M}.
  \label{eq:results-uvarov-measure}
\end{equation}
This is a probability measure of infinite support. Write
$\Psi_n^{(q,M)}$ for its monic orthogonal polynomials and set
\begin{equation}
  \begin{aligned}
    R_n&=\frac{(d)_n}{n!},\\
    D_{-1}&=1,\qquad
    D_n=1+M\sum_{k=0}^n R_k=1+M\frac{(d+1)_n}{n!},\\
    \gamma_n&=\overline q\,\frac{D_{n-1}}{MR_n}-n
      =\overline q\left(\frac{1}{MR_n}+\frac{n}{d}\right)-n,\\
    \beta_n&=\frac{d}{D_n},\qquad n\geq0 .
  \end{aligned}
  \label{eq:results-parameters}
\end{equation}
For $q\ne0$, we have $n+\gamma_n\ne0$. For $q=0$, we have
$\gamma_n=-n$.

The proof of Theorem~\ref{thm:third-order-distinct-circle-roots}
gives the common terminating representation
\begin{equation}
  \Psi_n^{(q,M)}(z)
   =\frac{(d)_n}{(q+1)_nD_{n-1}}
      {}_3F_2\left(
        \begin{matrix}-n,\ q+1,\ \beta_n+1\\
                       d+1,\ \beta_n
        \end{matrix};1-z\right),
  \qquad n\geq0 .
  \label{eq:distinct-roots-mixed-hypergeometric}
\end{equation}
The denominator parameters are positive, so this representation
also applies at $q=0$.

\begin{theorem}[The circular hypergeometric point-mass family]
\label{thm:third-order-family}
Let $M>0$ and let $q\in\mathbb C$ satisfy $\operatorname{Re}q>-\tfrac12$.
Write $\Psi_n=\Psi_n^{(q,M)}$. For every $n\geq0$,
\begin{equation}
  \Psi_n(z)=\frac{(d)_n}{(q+1)_nD_{n-1}}
    {}_3F_2\left(
      \begin{matrix}-n,\ q+1,\ \beta_n+1\\
                    d+1,\ \beta_n
      \end{matrix};1-z\right).
  \label{eq:distinct-roots-mixed-hypergeometricC}
\end{equation}
The denominator parameters $d+1$ and $\beta_n$ are positive.
The squared norms, values at $1$, and Verblunsky coefficients are
\begin{align}
  h_n(q,M):=\|\Psi_n\|_{L^2(\mu_{q,M})}^2
    &=h_n(q)\frac{D_n}{(1+M)D_{n-1}},
    && n\geq0, \label{eq:results-perturbed-norm}\\
  \Psi_n(1)&=\frac{P_n(1)}{D_{n-1}},
    && n\geq0, \label{eq:results-perturbed-value}\\
  \alpha_{n-1}^{(q,M)}
    &=-\overline{\left[
        \frac{(\overline q+1)_{n-1}}{(q+1)_n}
        \left(\overline q-\frac{MnR_n}{D_{n-1}}\right)
      \right]},
    && n\geq1. \label{eq:results-perturbed-verblunsky}
\end{align}

For every $n\geq1$, $\Psi_n$ satisfies
\begin{equation}
  z^2(1-z)y'''+B_2^{(0)}(z,n)y''+B_1^{(0)}(z,n)y'+C_n^{(0)}y=0,
  \label{eq:results-third-order-ode}
\end{equation}
where
\begin{align*}
  B_2^{(0)}(z,n)
    &=z\bigl[\gamma_n+2-n-\overline q
                  -(q+\gamma_n+5-n)z\bigr],\\
  B_1^{(0)}(z,n)
    &=\gamma_n(1-n-\overline q)
      +\bigl[n(q+\gamma_n+3)-(q+2)(\gamma_n+2)\bigr]z,\\
  C_n^{(0)}&=n(q+1)(\gamma_n+1).
\end{align*}
The operator $L_n^{(0)}$ in \eqref{eq:results-third-order-ode}
belongs to $\mathcal D_3$ and has leading coefficient $z^2(1-z)$.
Equivalently,
\begin{equation}
  \bigl[
    E(E-n-\overline q)(E+\gamma_n-1)
    -z(E-n)(E+q+1)(E+\gamma_n+1)
  \bigr]y=0.
  \label{eq:results-third-order-euler}
\end{equation}
If $\operatorname{Im}q\ne0$, the polynomial solution space of
\eqref{eq:results-third-order-ode} is one-dimensional for every
$n\geq1$, and $\Psi_n$ is its unique monic polynomial solution.

For $q\ne0$ and $n\geq0$, one also has
\begin{equation}
  \Psi_n(z)=\frac{(E+\gamma_n)P_n(z)}{n+\gamma_n}.
  \label{eq:results-perturbed-polynomials}
\end{equation}
Equivalently,
\begin{equation}
  \Psi_n(z)=\frac{1}{(n+\gamma_n)(q+1)_n}
       \sum_{k=0}^n\binom{n}{k}(\overline q)_{n-k}
                    (q+1)_k(k+\gamma_n)z^k.
  \label{eq:results-perturbed-finite-sum}
\end{equation}
If also $(\gamma_n)_k\ne0$ for $1\leq k\leq n$, then
\begin{equation}
  \Psi_n(z)=\frac{\gamma_n(\overline q)_n}
                  {(n+\gamma_n)(q+1)_n}
      {}_3F_2\left(
        \begin{matrix}-n,\ q+1,\ \gamma_n+1\\
                      1-n-\overline q,\ \gamma_n
        \end{matrix};z\right),
  \label{eq:results-third-order-hypergeometric}
\end{equation}
where the series is interpreted as the sum through degree $n$.
For $q\ne0$, the factors $(1-n-\overline q)_k$ are nonzero for
$1\leq k\leq n$.

For $n\geq5$, the minimal order in the degree-preserving class is
\begin{equation}
  \operatorname{ord}_{\mathrm{dp}}(\Psi_n)=
  \begin{cases}
    3, & \beta_n\ne q+1,\\
    2, & \beta_n=q+1.
  \end{cases}
  \label{eq:circular-mass-minimal-order}
\end{equation}
The equality $\beta_n=q+1$ requires real $q>0$ and occurs in at
most one degree for fixed $q,M$. In degrees $0$ and $1$ the
minimal order is one, and in degrees $3$ and $4$ it is two.
In degree $2$ it is two except when $q>0$ is real and
$\beta_2=\sqrt{d+3}-1$, in which case it is one.
\end{theorem}

\begin{remark}
For $q\in i\mathbb R\setminus\{0\}$, set $\alpha=q$ and $\beta=q/M$
in Tsujimoto and Zhedanov \cite[\S~11]{TsujimotoZhedanov2009}.
Their positive orthogonality measure on p.~27 has a point mass at
$z=1$ and normalizes to $\mu_{q,M}$. Their Eq.~(11.2) expresses the
corresponding monic polynomials $\Psi_n^{(q,M)}$ as terminating
${}_3F_2$ series in $z$. The denominator parameter
$-(\alpha+1)n-\beta$ is $\gamma_n=-(q+1)n-q/M$ in our notation.
\end{remark}

\begin{corollary}[The Lebesgue point-mass family]
\label{thm:lebesgue-mass-third-order}
For $q=0$ and $M>0$, the measure in \eqref{eq:results-uvarov-measure} is
\begin{equation}
  \mu_{0,M}=\frac{m_{\mathbb T}+M\delta_1}{1+M}.
  \label{eq:lebesgue-mass-measure}
\end{equation}
Put $\tau_n=M/(1+Mn)$ and write $\Psi_n=\Psi_n^{(0,M)}$.
Then
\begin{equation}
  \Psi_n(z)=z^n-\tau_n\sum_{k=0}^{n-1}z^k,\qquad n\geq0,
  \label{eq:lebesgue-mass-polynomials}
\end{equation}
with the empty sum interpreted as zero.
Here $\beta_n=1/(1+M(n+1))$, and
\eqref{eq:distinct-roots-mixed-hypergeometric} specializes to
\begin{equation}
  \Psi_n(z)=\frac{1}{1+Mn}
    {}_3F_2\left(
      \begin{matrix}-n,\ 1,\ \beta_n+1\\
                    2,\ \beta_n
      \end{matrix};1-z\right).
  \label{eq:lebesgue-mass-hypergeometric}
\end{equation}
The squared norms, values at $1$, and Verblunsky coefficients are
\begin{align}
  h_n(0,M)&=\frac{1+M(n+1)}{(1+M)(1+Mn)},
      && n\geq0, \label{eq:lebesgue-mass-norm}\\
  \Psi_n(1)&=\frac{1}{1+Mn},
      && n\geq0, \label{eq:lebesgue-mass-value}\\
  \alpha_{n-1}^{(0,M)}&=\frac{M}{1+Mn},
      && n\geq1. \label{eq:lebesgue-mass-verblunsky}
\end{align}
For $n\geq1$, \eqref{eq:results-third-order-ode} becomes
\begin{equation}
  \begin{split}
    z^2(1-z)y'''
    &+z\bigl[2-2n+(2n-5)z\bigr]y''\\
    &+(n-1)\bigl[n+(4-n)z\bigr]y'
      -n(n-1)y=0.
  \end{split}
  \label{eq:lebesgue-mass-ode}
\end{equation}
The operator $L_n^{(0)}$ is independent of $M$ and factors as
\[
  L_n^{(0)}=-(E-n)(E-n+1)\bigl((z-1)D+1\bigr),
  \qquad D=\frac{d}{dz}.
\]
Its polynomial solution space is
\[
  \ker_{\mathbb C[z]}L_n^{(0)}
    =\operatorname{span}_{\mathbb C}
       \left\{z^n,\ \sum_{k=0}^{n-1}z^k\right\}.
\]
The conditions of monicity, degree $n$, and
$\Psi_n(1)=1/(1+Mn)$ determine $\Psi_n$ in this space.
The minimal differential order in the degree-preserving class is
\begin{equation}
  \operatorname{ord}_{\mathrm{dp}}(\Psi_n)=
  \begin{cases}
    1, & n=0,1,\\
    2, & 2\leq n\leq4,\\
    3, & n\geq5.
  \end{cases}
  \label{eq:lebesgue-mass-minimal-order}
\end{equation}
\end{corollary}

\begin{remark}
\label{rem:lebesgue-mass-limit}
For fixed $M>0$ and $n\geq1$, as $q\to0$ the coefficients of
$\Psi_n^{(q,M)}$ converge to those in
\eqref{eq:lebesgue-mass-polynomials}, and the coefficients of
$L_n^{(0)}$ converge to those in \eqref{eq:lebesgue-mass-ode}.
\end{remark}

\begin{theorem}[Third-order OPUC equations with three distinct zeros of the leading coefficient]
\label{thm:third-order-distinct-circle-roots}
Let $q\in\mathbb C$ satisfy $\operatorname{Re}q>-\tfrac12$.
For $c\in\mathbb T\setminus\{1\}$, put
\begin{equation}
  A_{3,c}(z)=z(1-z)(z-c).
  \label{eq:third-order-distinct-leading}
\end{equation}
\medskip
\noindent\emph{(i) The circular hypergeometric point-mass family
and (ii) the Lebesgue point-mass family.}
For $M>0$, these are the measures $\mu_{q,M}$ in
\eqref{eq:results-uvarov-measure} with $q\ne0$ and $q=0$,
respectively. Their monic orthogonal polynomials are given
by \eqref{eq:distinct-roots-mixed-hypergeometric}.
For $n\geq1$, let $L_n^{(0)}$ denote the operator in
\eqref{eq:results-third-order-ode} for $q\ne0$ and in
\eqref{eq:lebesgue-mass-ode} for $q=0$. Set
\begin{align*}
  L_n^{(1)}
    &=z(1-z)^2D^3+B_2^{(1)}(z,n)D^2+B_1^{(1)}(z,n)D
      -n(q+1)(\beta_n+1),\\
  B_2^{(1)}(z,n)
    &=(1-z)\bigl[2-n-\overline q-(q+\beta_n+5-n)z\bigr],\\
  B_1^{(1)}(z,n)
    &=(d+1)\beta_n
      +\bigl[n(q+\beta_n+3)-(q+2)(\beta_n+2)\bigr](1-z).
\end{align*}
Both operators belong to $\mathcal D_3$ and annihilate
$\Psi_n^{(q,M)}$. Hence
\begin{equation}
  L_{n,c}\Psi_n^{(q,M)}=0,\qquad
  L_{n,c}=(1-c)L_n^{(0)}-cL_n^{(1)}.
  \label{eq:distinct-roots-mixed-ode}
\end{equation}
The operator $L_{n,c}$ has leading coefficient $A_{3,c}$, coefficients
$B_{j,c}=(1-c)B_j^{(0)}-cB_j^{(1)}$ for $j=1,2$, and
constant term $C_{n,c}=n(q+1)[1+(1-c)\gamma_n+c\beta_n]$.

The pushforward of $\mu_{q,M}$ under $z\mapsto cz$ has monic
orthogonal polynomials $c^n\Psi_n^{(q,M)}(z/c)$, which also
satisfy equations in $\mathcal D_3$ with leading coefficient $A_{3,c}$.

\medskip
\noindent\emph{(iii) The quadratic pullback family.}
Suppose $c=-1$ and $q\ne0$, and consider the probability measure
\begin{equation}
  d\sigma_q(z)=w_q(z^2)\,dm_{\mathbb T}(z).
  \label{eq:distinct-roots-pullback-measure}
\end{equation}
Its monic orthogonal polynomials are
\begin{equation}
  \Phi_{2m+\varepsilon}^{(\sigma_q)}(z)
       =z^\varepsilon P_m^{(q)}(z^2),
  \qquad m\geq0,\quad \varepsilon\in\{0,1\}.
  \label{eq:distinct-roots-pullback-polynomials}
\end{equation}
For $n=2m+\varepsilon\geq1$, an equation for these polynomials
with leading coefficient $A_{3,-1}(z)=z(1-z^2)$ is
\begin{equation}
  \begin{split}
    z(1-z^2)y'''
    &+\bigl[2-n-2\overline q-(2q+6-n)z^2\bigr]y''\\
    &+\bigl[n(2q+4)-(2+\varepsilon)(2q+3-\varepsilon)\bigr]zy'\\
    &+n(1+\varepsilon)(2q+2-\varepsilon)y=0.
  \end{split}
  \label{eq:distinct-roots-pullback-ode}
\end{equation}

\medskip
\noindent\emph{Minimal order in the degree-preserving class.}
In \textup{(i)}, for the circular hypergeometric point-mass polynomials,
\[
  \operatorname{ord}_{\mathrm{dp}}\bigl(\Psi_n^{(q,M)}\bigr)=3
  \quad\Longleftrightarrow\quad n\geq5\ \text{and}\ \beta_n\ne q+1.
\]
If $n\geq5$ and $\beta_n=q+1$, the minimal order is two.
The equality $\beta_n=q+1$ requires real $q>0$ and can occur in
at most one degree for fixed $q,M$. In \textup{(ii)}, the minimal
orders are given by \eqref{eq:lebesgue-mass-minimal-order}.
Rotation preserves the minimal orders in both families.

In \textup{(iii)}, for both $\varepsilon=0$ and $\varepsilon=1$,
\[
  \operatorname{ord}_{\mathrm{dp}}\bigl(\Phi_{2m+\varepsilon}^{(\sigma_q)}\bigr)
  =
  \begin{cases}
    1, & m=0,\\
    2, & m=1,2,\\
    3, & m\geq3.
  \end{cases}
\]
\end{theorem}

\begin{remark}
\label{rem:distinct-roots-repeated-root}
For the unrotated point-mass measures, \eqref{eq:distinct-roots-mixed-ode}
holds for every $c\in\mathbb C$. At $c=1$, the leading coefficient
is $A_{3,1}(z)=-z(1-z)^2$, and multiplication by $-1$ gives
the repeated-root equation $L_n^{(1)}y=0$ with leading coefficient
$z(1-z)^2$. The pullback in \textup{(iii)} corresponds to $c=-1$.
\end{remark}

\begin{remark}[CMV normalization and minimal order]
For the leading coefficients $A_{3,c}(z)=z(1-z)(z-c)$ with
$|c|=1$ and $z^2(1-z)$, Theorem~\ref{thm:hessenberg-cmv-equivalence}
gives, respectively,
\[
  A_3^\sharp(z)=-\overline c\,z^2A_3(z),
  \qquad
  A_3^\sharp(z)=zA_3(z).
\]
For each chosen $A_3$, take the normalizing Laurent units
$F_{2m}=1$ and $F_{2m+1}=\eta^{-1}$, where $A_3^\sharp=\eta A_3$.
The odd-index multipliers are $-cz^{-2}$ and $z^{-1}$,
respectively. Writing $\Phi_n$ for the ordinary polynomials
of the family under consideration and $\chi_n=T_n\Phi_n$,
if $L_n\Phi_n=0$ with leading coefficient $A_3$, then
$\widehat L_n=F_nT_nL_nT_n^{-1}$ annihilates $\chi_n$ and has
leading coefficient $A_3$ in both parities.

For a fixed $n$, using the same $F_n$ at every order gives
\[
  \min\bigl\{r\geq1:\ \exists\,0\ne K\in F_n\mathcal C_{r,n},
                        \ K\chi_n=0\bigr\}
       =\operatorname{ord}_{\mathrm{dp}}(\Phi_n).
\]
Thus the same minimal-order conclusion holds for the normalized
CMV equations. In particular, for the pullback in \textup{(iii)},
$F_{2m+1}=z^{-2}$ and the normalized leading coefficient is
$z(1-z^2)$ in both parities.
\end{remark}

\begin{remark}[The quadratic pullback and Jacobi OPUC]
For real $q>-\tfrac12$, $q\ne0$, the density of $\sigma_q$
in \eqref{eq:distinct-roots-pullback-measure} is proportional to
\[
  |1-e^{2i\theta}|^{2q}
     =4^q(1-\cos\theta)^q(1+\cos\theta)^q .
\]
This is the Jacobi weight with $\alpha=\beta=q-\tfrac12$.
The associated CMV Laurent polynomials $\chi_n^{(\sigma_q)}$
have real coefficients. In the ordering of Vinet and
Zhedanov~\cite{VinetZhedanovCMV2026},
$\psi_n^{(\sigma_q)}=R\chi_n^{(\sigma_q)}$ with
$Rf(z)=f(z^{-1})$. These polynomials are eigenfunctions of
the differential--reflection operator
\[
  E+\frac{2qz^2}{1-z^2}(R-I),
\]
where $I$ is the identity.

For any admissible complex $q\ne0$, the base polynomials
$P_m^{(q)}(w)$ satisfy $L_m^{\mathrm{base}}P_m^{(q)}=0$, where
\[
  L_m^{\mathrm{base}}
    =w(1-w)D_w^2
     +\bigl[1-m-\overline q-(q+2-m)w\bigr]D_w+m(q+1),
  \qquad D_w=\frac{d}{dw}.
\]
Setting $y(z)=\Phi_{2m}^{(\sigma_q)}(z)=P_m^{(q)}(z^2)$, the
chain rule gives
\[
  (1-z^2)y''
     +\left[\frac{1-2(m+\overline q)}{z}+(2m-2q-3)z\right]y'
     +4m(q+1)y=0,\qquad m\geq1 .
\]
Multiplication by $z$ clears the pole and gives $z(1-z^2)$
as the coefficient of $D^2$, which has degree three. This
second-order equation therefore lies outside $\mathcal D_2$.
\end{remark}

The measures in \textup{(i)} and \textup{(ii)} have a positive
point mass. In \textup{(iii)}, the map $z\mapsto z^2$ sends
$m_{\mathbb T}$ to itself and sends $\sigma_q$ to $\nu_q$.
By \eqref{eq:results-circular-hypergeometric-polynomials},
$\int_{\mathbb T}z\,d\nu_q(z)=-\overline q/(q+1)\ne0$, so
$\nu_q\ne m_{\mathbb T}$ and hence $\sigma_q\ne m_{\mathbb T}$.
Theorem~\ref{thm:fixed-operator-rigidity} therefore excludes a
common scalar differential eigenoperator of finite positive
order for each family in either formulation.

\section{Proof of the degree-dependent equivalence}
\label{1}

\begin{proof}[Proof of Theorem~\ref{thm:hessenberg-cmv-equivalence}]
\leavevmode
\begin{enumerate}
\item[(i)] \emph{Conjugation and equivalence of equations.}
By definition, conjugation by $T_n$ maps $\mathcal D_r$ onto
$\mathcal C_{r,n}$, with inverse given by conjugation by $T_n^{-1}$.
The conjugated operator is complex-linear on $\mathcal R$ because
$T_n$ and $T_n^{-1}$ are either both complex-linear or both
conjugate-linear. The map on operators is additive, and for
$c\in\mathbb C$,
\[
  T_n(cL)T_n^{-1}=
  \begin{cases}
    cT_nLT_n^{-1}, & n \text{ even},\\
    \overline c\,T_nLT_n^{-1}, & n \text{ odd}.
  \end{cases}
\]
The equivalence of the homogeneous equations follows from
\eqref{eq:results-cmv-annihilation} and the invertibility of $T_n$.

To check preservation of order, let $g\in\mathcal R$ be the
argument of the conjugated operator. In the CMV equation,
$g=\chi_n$. The summand formulas in
Subsection~\ref{subsec:differential-framework} give
\[
\begin{aligned}
  \bigl(T_{2m}(A_jD^j)T_{2m}^{-1}\bigr)g
    &=z^{-j}A_j(z)(E+m)^{\underline j}g,\\
  \bigl(T_{2m+1}(A_jD^j)T_{2m+1}^{-1}\bigr)g
    &=z^jA_j^\dagger(z)(m-E)^{\underline j}g.
\end{aligned}
\]
The two falling factorials have degree $j$ in $E$, with
highest-degree terms $E^j$ and $(-1)^jE^j$, respectively.
Since $E^jg$ equals $z^jD^jg$ plus terms involving lower
derivatives of $g$, the coefficients multiplying $D^jg$ are
$A_j(z)$ for even $n$ and $(-1)^jz^{2j}A_j^\dagger(z)$ for odd $n$.

If $L$ has order $s\leq r$, each conjugated summand with $j<s$
involves derivatives of $g$ of order at most $j$. Thus the
coefficient multiplying $D^sg$ comes entirely from the conjugate
of $A_sD^s$. It is nonzero in either parity because $A_s\ne0$,
so conjugation preserves the order.

\item[(ii)] \emph{Leading coefficient under conjugation.}
With $s=r$, the coefficient computed in \textup{(i)} is $A_r(z)$
at even indices and $(-1)^rz^{2r}A_r^\dagger(z)=A_r^\sharp(z)$
at odd indices. This gives the stated formula for
$\widetilde A_r(z,n)$.

\item[(iii)] \emph{Normalization to the common coefficient
$A_rA_r^\sharp$.}
Left multiplication by $A_r^\sharp$ at even indices and by $A_r$
at odd indices gives
\[
  \widehat L_{2m}=A_r^\sharp\widetilde L_{2m}
    \in A_r^\sharp\mathcal C_{r,2m},
  \qquad
  \widehat L_{2m+1}=A_r\widetilde L_{2m+1}
    \in A_r\mathcal C_{r,2m+1}.
\]
By \textup{(ii)}, both operators have leading coefficient
$A_rA_r^\sharp$. The effect of these multiplications on the
solution spaces is established in \textup{(v)}.

\item[(iv)] \emph{Normalization to the original coefficient $A_r$.}
At an odd index, a nonzero Laurent monomial $F$ restores the
coefficient $A_r$ precisely when $FA_r^\sharp=A_r$, or equivalently
when $A_r^\sharp=\eta A_r$ for the Laurent unit $\eta=F^{-1}$.
Write
\[
  A_r(z)=a z^\nu\prod_{j=1}^{d-\nu}(z-\zeta_j),
  \qquad
  a\ne0,\quad d=\deg A_r,\quad \nu=\operatorname{ord}_0 A_r,
  \quad \zeta_j\ne0.
\]
Then
\[
  A_r^\sharp(z)=(-1)^r\overline a\,z^{2r-d}
      \prod_{j=1}^{d-\nu}(1-\overline{\zeta_j}z).
\]
Its nonzero zeros are therefore the $1/\overline{\zeta_j}$ with
multiplicity. Two nonzero Laurent polynomials differ by a Laurent
unit precisely when they have the same multiset of nonzero zeros.
Hence the normalization exists exactly when reciprocal conjugation
preserves the multiset of nonzero zeros of $A_r$. In that case,
\[
  \eta(z)=(-1)^{r+d-\nu}\frac{\overline a}{a}
       \left(\prod_{j=1}^{d-\nu}\overline{\zeta_j}\right)
       z^{2r-d-\nu}.
\]
Taking $F=1$ at even indices and $F=\eta^{-1}$ at odd indices
gives the common leading coefficient $A_r$ and the classes
$\mathcal C_{r,2m}$ and $\eta^{-1}\mathcal C_{r,2m+1}$,
respectively. The condition holds in particular when every
$\zeta_j$ lies on $\mathbb T$, since then
$1/\overline{\zeta_j}=\zeta_j$.

\item[(v)] \emph{Order and solution spaces under normalization.}
For fixed $F\in\mathcal R\setminus\{0\}$, the map
$L\mapsto FT_nLT_n^{-1}$ is a bijection from $\mathcal D_r$
onto $F\mathcal C_{r,n}$. Its inverse divides the coefficients
by $F$ and then conjugates by $T_n^{-1}$. Since $\mathcal R$ is
an integral domain, multiplication by $F$ preserves the order
of each nonzero operator and, for every $g\in\mathcal R$,
\[
  FT_nLT_n^{-1}g=0
  \quad\Longleftrightarrow\quad
  T_nLT_n^{-1}g=0.
\]
By \textup{(ii)}, the leading-coefficient map at order $r$ is
injective. Thus operators with prescribed leading coefficient
$A_r$ correspond exactly to operators in the scaled class with
the associated leading coefficient.

For each $1\leq s\leq r$, with the same $F$ held fixed, this
bijection carries the annihilators of $\Phi_n$ in $\mathcal D_s$
onto the annihilators of $\chi_n$ in $F\mathcal C_{s,n}$.
Consequently, the minimal order is preserved in the corresponding
classes.
\end{enumerate}
\end{proof}

 \section{Proofs of Theorem~\ref{thm:fixed-operator-rigidity}
and Corollary~\ref{cor:fixed-operator-nonexistence}}
\label{sec:proof-fixed-operator-rigidity}

\begin{proof}[Proof of Theorem~\ref{thm:fixed-operator-rigidity}]
Suppose that $\Phi_n(z)=z^n$ for arbitrarily large $n$.
For any integer $k\geq1$, choose such an $n\geq k$.
By \eqref{eq:results-opuc-orthogonality},
\[
  u(z^k)=u(z^{-(n-k)}\Phi_n)=0.
\]
Hermiticity gives $u(z^{-k})=\overline{u(z^k)}=0$, and
normalization gives $u(1)=1$. Thus
\begin{equation}
  \Phi_n(z)=z^n\text{ for arbitrarily large }n
  \quad\Longrightarrow\quad u=u_{m_{\mathbb T}}.
  \label{eq:proof-rigidity-monomial-criterion}
\end{equation}

\medskip
\noindent\emph{The implication $(a)\Rightarrow(c)$.}
Assume \textup{(a)} and write $\mathcal L=\mathcal L_{\mathrm H}$.
Let $Z$ denote multiplication by $z$. Since
$(zf)^\dagger=z^{-1}f^\dagger$, we have
\begin{equation}
  [Zf,Zg]_u=[f,g]_u,\qquad f,g\in\mathbb C[z].
  \label{eq:proof-rigidity-shift-invariance}
\end{equation}

\smallskip
\noindent\emph{Degree bounds and the polynomial eigenvalue.}
Write $A_j(z)=\sum_{\ell\geq0}a_{j,\ell}z^\ell$, with absent
coefficients set to zero. Suppose that
\[
  d_*=\max_{\substack{0\leq j\leq r\\ A_j\not\equiv0}}
      (\deg A_j-j)>0.
\]
The operator increases degrees by at most $d_*$. Since $\Phi_n$
is monic, the coefficient of $z^{n+d_*}$ in $\mathcal L\Phi_n$
equals that in $\mathcal Lz^n$. By \eqref{eq:results-fixed-eigenvalue}
this gives
\[
  \sum_{j=0}^r a_{j,j+d_*}n^{\underline j}=0
  \qquad\text{for all sufficiently large }n.
\]
The left-hand side is a polynomial in $n$. The linear
independence of the falling factorials forces every
$a_{j,j+d_*}$ to vanish, contradicting the definition of $d_*$.
Consequently,
\begin{equation}
  \deg A_j\leq j\quad\text{whenever }A_j\not\equiv0,
  \qquad \mathcal L(\mathcal P_N)\subseteq\mathcal P_N.
  \label{eq:proof-rigidity-degree-bounds}
\end{equation}
Comparison of the coefficient of $z^n$ now gives
\begin{equation}
  \lambda_n=\Lambda(n)\quad(n\geq N_{\mathrm H}),
  \qquad
  \Lambda(x)=\sum_{j=0}^r a_{j,j}x^{\underline j}.
  \label{eq:proof-rigidity-eigenvalue-polynomial}
\end{equation}

\smallskip
\noindent\emph{Identification of the leading coefficient.}
The space $\mathcal P_{N_{\mathrm H}-1}$ is $\mathcal L$-invariant,
where $\mathcal P_{-1}=\{0\}$. Its restricted Hermitian form is
nondegenerate by quasi-definiteness. Define a linear map $\mathcal B$
on $\mathbb C[z]$ by taking the algebraic adjoint of the restriction
of $\mathcal L$ on $\mathcal P_{N_{\mathrm H}-1}$ and setting
\[
  \mathcal B\Phi_n=\overline{\Lambda(n)}\Phi_n,
  \qquad n\geq N_{\mathrm H}.
\]
The orthogonal decomposition
\[
  \mathcal P_N=\mathcal P_{N_{\mathrm H}-1}\oplus
   \operatorname{span}\{\Phi_{N_{\mathrm H}},\ldots,\Phi_N\},
  \qquad N\geq N_{\mathrm H},
\]
gives
\begin{equation}
  [\mathcal Bf,g]_u=[f,\mathcal Lg]_u,\qquad
  f,g\in\mathbb C[z],
  \label{eq:proof-rigidity-algebraic-adjoint}
\end{equation}
and also
\begin{equation}
  \mathcal B(\mathcal P_N)\subseteq\mathcal P_N,
  \qquad N\geq N_{\mathrm H}.
  \label{eq:proof-rigidity-adjoint-degree}
\end{equation}

For a linear operator $U$ on $\mathbb C[z]$ set $\Delta(U)=UZ-ZU$.
Its iterate is
\[
  \Delta^r(U)=\sum_{j=0}^r(-1)^{r-j}\binom rj Z^{r-j}UZ^j.
\]
Using \eqref{eq:proof-rigidity-shift-invariance} and
\eqref{eq:proof-rigidity-algebraic-adjoint} in this expansion gives
\begin{align*}
  [\Delta^r(\mathcal B)f,Z^rg]_u
    &=\sum_{j=0}^r(-1)^{r-j}\binom rj
                 [\mathcal BZ^jf,Z^jg]_u\\
    &=\sum_{j=0}^r(-1)^{r-j}\binom rj
                 [Z^jf,\mathcal LZ^jg]_u\\
    &=[Z^rf,\Delta^r(\mathcal L)g]_u .
\end{align*}
Since $\Delta(A_jD^j)=jA_jD^{j-1}$ for $j\geq1$ and
$\Delta(A_0)=0$, it follows that
\begin{equation}
  [\Delta^r(\mathcal B)f,Z^rg]_u=r![Z^rf,A_rg]_u .
  \label{eq:proof-rigidity-adjoint-commutator}
\end{equation}
Put $H(z)=z^{2r}A_r^\dagger(z)$. By
\eqref{eq:proof-rigidity-degree-bounds}, $H$ is a nonzero
polynomial supported in the powers $z^r,\ldots,z^{2r}$.
As $H^\dagger=z^{-2r}A_r$, we have
$[Hf,Z^rg]_u=[Z^rf,A_rg]_u$. Therefore
\begin{equation}
  \Delta^r(\mathcal B)f-r!Hf\in W_r,\qquad
  W_r=\{p\in\mathbb C[z]:[p,Z^rg]_u=0
                         \text{ for all }g\in\mathbb C[z]\}.
  \label{eq:proof-rigidity-adjoint-error}
\end{equation}
The conjugate-linear map $p\mapsto([p,z^k]_u)_{k=0}^{r-1}$
is injective on $W_r$. Indeed, a vector in its kernel is
orthogonal to every polynomial and hence vanishes by
nondegeneracy on any $\mathcal P_N$ containing it.
Thus $\dim W_r\leq r$ and $W_r\subseteq\mathcal P_d$ for some $d$.

For $N\geq N_{\mathrm H}$,
\eqref{eq:proof-rigidity-adjoint-degree} gives
$\Delta^r(\mathcal B)z^N\in\mathcal P_{N+r}$ by the commutator
expansion. Applying \eqref{eq:proof-rigidity-adjoint-error} to
$z^N$ then gives $Hz^N\in\mathcal P_{N+r}$ for all large $N$.
Hence $\deg H\leq r$. The support of $H$ therefore forces
\begin{equation}
  A_r(z)=a_{r,r}z^r,\qquad a_{r,r}\ne0,\qquad \deg\Lambda=r.
  \label{eq:proof-rigidity-principal-monomial}
\end{equation}

\smallskip
\noindent\emph{The coefficient recurrence and a uniform bound.}
For $1\leq\ell\leq r$ define
\begin{equation}
  Q_\ell(x)=\sum_{j=\ell}^r a_{j,j-\ell}x^{\underline j}.
  \label{eq:proof-rigidity-lowering-polynomials}
\end{equation}
By \eqref{eq:proof-rigidity-principal-monomial}, the term with
$j=r$ vanishes. Each remaining term is divisible by
$x^{\underline\ell}$. In particular,
\begin{equation}
  \deg Q_\ell\leq r-1,\qquad Q_\ell(k)=0
       \quad(k=0,\ldots,\ell-1),
  \label{eq:proof-rigidity-lowering-properties}
\end{equation}
where the degree bound includes $Q_\ell\equiv0$. For $k\geq0$,
\begin{equation}
  \mathcal Lz^k=\Lambda(k)z^k+
       \sum_{\ell=1}^{\min\{r,k\}}Q_\ell(k)z^{k-\ell}.
  \label{eq:proof-rigidity-action-monomials}
\end{equation}
Write $\Phi_n(z)=\sum_{j=0}^n c_{n,j}z^{n-j}$ with $c_{n,0}=1$.
Comparing coefficients in \eqref{eq:results-fixed-eigenvalue} yields
\begin{equation}
  [\Lambda(n)-\Lambda(n-j)]c_{n,j}
    =\sum_{\ell=1}^{\min\{r,j\}}
       Q_\ell(n-j+\ell)c_{n,j-\ell},
  \qquad 1\leq j\leq n,\quad n\geq N_{\mathrm H}.
  \label{eq:proof-rigidity-coefficient-recurrence}
\end{equation}
For $1\leq j\leq n$, the leading monomial of $\Lambda$ satisfies
$n^r-(n-j)^r\geq jn^{r-1}$. The lower monomials satisfy
$0\leq n^k-(n-j)^k\leq kj n^{k-1}$ for $1\leq k<r$.
The constant term cancels. The triangle inequality and
\eqref{eq:proof-rigidity-principal-monomial} therefore give
an integer $N_1\geq\max\{N_{\mathrm H},1\}$ such that
\begin{equation}
  |\Lambda(n)-\Lambda(n-j)|
    \geq \tfrac12 |a_{r,r}|\,j n^{r-1},
  \qquad n\geq N_1,\quad 1\leq j\leq n .
  \label{eq:proof-rigidity-uniform-gap}
\end{equation}
For each term in \eqref{eq:proof-rigidity-coefficient-recurrence}
we have $1\leq n-j+\ell\leq n$. The degree bound on $Q_\ell$
and \eqref{eq:proof-rigidity-uniform-gap} give a constant
$C>0$ independent of $n$ and $j$ such that
\begin{equation}
  |c_{n,j}|\leq\frac{C}{j}
      \sum_{\ell=1}^{\min\{r,j\}}|c_{n,j-\ell}|,
  \qquad n\geq N_1,\quad 1\leq j\leq n .
  \label{eq:proof-rigidity-majorant-recurrence}
\end{equation}

Let
\[
  F(w)=\exp\left(C\sum_{\ell=1}^r\frac{w^\ell}{\ell}\right)
       =\sum_{j=0}^\infty d_jw^j .
\]
From $F'=C(1+w+\cdots+w^{r-1})F$ one obtains $d_0=1$ and
$jd_j=C\sum_{\ell=1}^{\min\{r,j\}}d_{j-\ell}$ for $j\geq1$.
These coefficients are nonnegative. Induction in
\eqref{eq:proof-rigidity-majorant-recurrence} gives
$|c_{n,j}|\leq d_j$. Since $2^j d_j\leq F(2)$, we have
\begin{equation}
  |c_{n,j}|\leq C_*2^{-j},\qquad
  n\geq N_1,\quad 0\leq j\leq n,\qquad C_*=F(2).
  \label{eq:proof-rigidity-uniform-coefficient-bound}
\end{equation}
In particular, \eqref{eq:results-verblunsky} gives
\begin{equation}
  |\alpha_n|=|c_{n+1,n+1}|
       \leq C_*2^{-(n+1)},\qquad n\geq N_1.
  \label{eq:proof-rigidity-verblunsky-decay}
\end{equation}

\smallskip
\noindent\emph{Stabilization of the coefficients.}
Define rational functions $S_0(x)=1$ and, for $j\geq1$,
\[
  S_j(x)=
  \frac{\displaystyle\sum_{\ell=1}^{\min\{r,j\}}
         Q_\ell(x-j+\ell)S_{j-\ell}(x)}
       {\Lambda(x)-\Lambda(x-j)} .
\]
For every $n\geq N_1$, \eqref{eq:proof-rigidity-uniform-gap}
ensures that this recursion can be evaluated at $x=n$ for all
$0\leq j\leq n$. Induction in
\eqref{eq:proof-rigidity-coefficient-recurrence} then gives
\begin{equation}
  c_{n,j}=S_j(n),\qquad n\geq N_1,\quad 0\leq j\leq n .
  \label{eq:proof-rigidity-rational-dependence}
\end{equation}
By the first Szeg\H{o} recurrence in \eqref{eq:results-szego-recurrence}
and $\Phi_n^*(z)=\sum_{k=0}^n\overline{c_{n,k}}z^k$, we have
\begin{equation}
  c_{n+1,j}-c_{n,j}
    =-\overline{\alpha_n}\,\overline{c_{n,n+1-j}},
  \qquad 1\leq j\leq n .
  \label{eq:proof-rigidity-szego-coefficients}
\end{equation}
For each fixed $j$, the uniform bounds above imply
$S_j(n+1)-S_j(n)=O(2^{-n})$. A nonzero rational function
is asymptotic at positive infinity to a nonzero constant times
an integral power of its argument. Consequently
$S_j(x+1)=S_j(x)$ as rational functions. A periodic rational
function is constant, since any finite pole would give infinitely
many poles and a periodic polynomial is constant. Write
$S_j\equiv s_j$, with $s_0=1$.

The defining recurrence for $S_j$ now gives the polynomial identity
\begin{equation}
  [\Lambda(x)-\Lambda(x-j)]s_j
    =\sum_{\ell=1}^{\min\{r,j\}}
        Q_\ell(x-j+\ell)s_{j-\ell},
  \qquad j\geq1 .
  \label{eq:proof-rigidity-stabilized-identity}
\end{equation}
At $x=j-1$, \eqref{eq:proof-rigidity-lowering-properties} makes
the right-hand side zero, so
\begin{equation}
  [\Lambda(j-1)-\Lambda(-1)]s_j=0,\qquad j\geq1 .
  \label{eq:proof-rigidity-finite-tail}
\end{equation}
Since $\Lambda$ is nonconstant, only finitely many $s_j$ are
nonzero. Put $J=\max\{j\geq0:s_j\ne0\}$ and
$P(z)=\sum_{j=0}^J s_jz^{J-j}$. Then $P(0)=s_J\ne0$ and
\eqref{eq:proof-rigidity-rational-dependence} gives
\begin{equation}
  \Phi_n(z)=z^{n-J}P(z),\qquad n\geq\max\{N_1,J\}.
  \label{eq:proof-rigidity-common-factor}
\end{equation}

\smallskip
\noindent\emph{Vanishing of the lowering terms.}
If some $Q_\ell\not\equiv0$, let $\ell_*$ be the largest such
index. For $n\geq\max\{N_1,J+\ell_*\}$, the coefficient of
$z^{n-J-\ell_*}$ in $\mathcal L\Phi_n$ comes only from the
shift by $\ell_*$ of the lowest term $s_Jz^{n-J}$.
By \eqref{eq:proof-rigidity-action-monomials}, it is
$s_JQ_{\ell_*}(n-J)$. The coefficient of that power in
$\Lambda(n)\Phi_n$ is zero. Since $s_J\ne0$, this forces
$Q_{\ell_*}(n-J)=0$ for all sufficiently large $n$, a
contradiction. Hence every $Q_\ell$ with $\ell\geq1$ vanishes.

The falling factorials form a basis, so
\eqref{eq:proof-rigidity-lowering-polynomials} now gives
$A_j(z)=a_{j,j}z^j$ for every $j$. Using $z^jD^j=E^{\underline j}$,
as seen on monomials, we obtain $\mathcal L_{\mathrm H}=p_{\mathrm H}(E)$
with $p_{\mathrm H}=\Lambda$ and $\deg p_{\mathrm H}=r$.
With the right-hand side of
\eqref{eq:proof-rigidity-coefficient-recurrence} zero, the
bound \eqref{eq:proof-rigidity-uniform-gap} forces $c_{n,j}=0$
for $1\leq j\leq n$ and $n\geq N_1$. Thus $\Phi_n=z^n$ for
all such $n$, and \eqref{eq:proof-rigidity-monomial-criterion}
gives \textup{(c)}.

\medskip
\noindent\emph{The implication $(b)\Rightarrow(c)$.}
Assume \textup{(b)}. Let
$\mathcal V_N=\operatorname{span}\{z^{k_0},\ldots,z^{k_N}\}$
for the ordering in Subsection~\ref{subsec:differential-framework}.
The formulas for $T_n$ and the monicity of $\chi_n$ give
$\chi_n-z^{k_n}\in\mathcal V_{n-1}$, where $\mathcal V_{-1}=\{0\}$.
Thus $\mathcal V_N=\operatorname{span}\{\chi_0,\ldots,\chi_N\}$.
In particular,
$\mathcal V_{2m}=\operatorname{span}\{z^{-m},\ldots,z^m\}$.

For all sufficiently large $m$, this space contains the
finitely many images $\mathcal L_{\mathrm C}\chi_j$ with
$j<N_{\mathrm C}$. The remaining basis vectors $\chi_j$ with
$N_{\mathrm C}\leq j\leq 2m$ are eigenfunctions. Hence
\begin{equation}
  \mathcal L_{\mathrm C}(\mathcal V_{2m})\subseteq\mathcal V_{2m}
  \qquad\text{for all sufficiently large }m .
  \label{eq:proof-rigidity-cmv-invariance}
\end{equation}
Write $B_j(z)=\sum_{a\in\mathbb Z}b_{j,a}z^a$.
For some integer $s\geq0$ independent of $k$, the action on
Laurent monomials is
\begin{equation}
  \mathcal L_{\mathrm C}z^k
    =\sum_{\ell=-s}^s P_\ell(k)z^{k+\ell},\qquad
  P_\ell(x)=\sum_{j=0}^r b_{j,j+\ell}x^{\underline j},
  \qquad k\in\mathbb Z.
  \label{eq:proof-rigidity-cmv-action}
\end{equation}
Applying \eqref{eq:proof-rigidity-cmv-invariance} to $z^m$
and $z^{-m}$ gives $P_\ell(m)=0$ for $\ell>0$ and
$P_\ell(-m)=0$ for $\ell<0$ for all large $m$. Thus
$P_\ell\equiv0$ for $\ell\ne0$. By linear independence of
the falling factorials, $B_j(z)=b_{j,j}z^j$ for every $j$.
It follows that
\[
  \mathcal L_{\mathrm C}=p_{\mathrm C}(E),\qquad
  p_{\mathrm C}(x)=\sum_{j=0}^r b_{j,j}x^{\underline j},
  \qquad \deg p_{\mathrm C}=r,
\]
the last equality following from $B_r\not\equiv0$.

Comparing the coefficient of $z^{k_n}$ gives
$\lambda_n^{\mathrm C}=p_{\mathrm C}(k_n)$ for $n\geq N_{\mathrm C}$.
Since $r\geq1$ and $|k_n|\to\infty$, we have
$|p_{\mathrm C}(k_n)|\to\infty$. Hence there are arbitrarily
large indices at which this modulus exceeds all previous moduli.
At these indices,
\begin{equation}
  p_{\mathrm C}(k_n)\notin
     \{p_{\mathrm C}(k_0),\ldots,p_{\mathrm C}(k_{n-1})\}.
  \label{eq:proof-rigidity-cmv-new-eigenvalues}
\end{equation}
For any such $n\geq N_{\mathrm C}$, write
$\chi_n=z^{k_n}+\sum_{j=0}^{n-1}d_{n,j}z^{k_j}$.
The eigenfunction equation gives
\[
  [p_{\mathrm C}(k_j)-p_{\mathrm C}(k_n)]d_{n,j}=0,
  \qquad 0\leq j<n.
\]
By \eqref{eq:proof-rigidity-cmv-new-eigenvalues}, every
$d_{n,j}$ vanishes. Hence $\chi_n=z^{k_n}$ for arbitrarily
large $n$. Since $T_nz^n=z^{k_n}$ and $T_n$ is invertible,
$\Phi_n=z^n$ at the same indices. By
\eqref{eq:proof-rigidity-monomial-criterion}, \textup{(c)} follows.

\medskip
\noindent\emph{The converse implications.}
Under \textup{(c)}, the moments of $u_{m_{\mathbb T}}$ give
$\Phi_n(z)=z^n$ for every $n$, so $\chi_n(z)=z^{k_n}$. These
are the sequences in \eqref{eq:results-rigidity-conclusion}.
For any $p\in\mathbb C[t]$ of degree $r$, the expansion
$p(t)=\sum_{j=0}^r\gamma_j t^{\underline j}$ has $\gamma_r\ne0$.
Thus $p(E)=\sum_{j=0}^r\gamma_j z^jD^j$ is an admissible operator
of order $r$ in both formulations, and
\[
  p(E)\Phi_n=p(n)\Phi_n,\qquad
  p(E)\chi_n=p(k_n)\chi_n,\qquad n\geq0 .
\]
This proves both converse implications. Together with the
operator forms obtained in \textup{(a)} and \textup{(b)}, these
identities give the eigenvalues in \eqref{eq:results-rigidity-spectrum}.
\end{proof}

\begin{remark}
The equivalence between conditions {\rm(a)} and {\rm(b)}
is not an immediate consequence of
Theorem~\ref{thm:hessenberg-cmv-equivalence}, since conjugation
by $T_n$ does not generally preserve the independence of
the differential coefficients from $n$. It is established
here through the common characterization {\rm(c)}.
\end{remark}

\begin{proof}[Proof of Corollary~\ref{cor:fixed-operator-nonexistence}]
Since $\mu$ is real and $\mu(\mathbb T)=1$, its Laurent moment
functional $u_\mu$ is Hermitian and normalized. It is
quasi-definite by hypothesis. If either eigenfunction condition
holds for all sufficiently large indices, apply
Theorem~\ref{thm:fixed-operator-rigidity} with $r$ equal to the
order of the operator. This gives $u_\mu=u_{m_{\mathbb T}}$, or
\[
  \int_{\mathbb T} f(z)\,d(\mu-m_{\mathbb T})(z)=0,
  \qquad f\in\mathcal R.
\]
The Laurent polynomials contain the constants, separate points
of $\mathbb T$, and are closed under complex conjugation on
$\mathbb T$. By Stone--Weierstrass they are uniformly dense in
$C(\mathbb T)$. Integration against $\mu-m_{\mathbb T}$ is
continuous for the uniform norm, so the identity extends to
$C(\mathbb T)$. Uniqueness of finite signed Borel measures
from their integrals against continuous functions gives
$\mu=m_{\mathbb T}$, contradicting the hypothesis.
\end{proof}

\section{Proof of the circular hypergeometric point-mass theorem}
\label{sec:proof-third-order-family}

\begin{proof}[Proof of Theorem~\ref{thm:third-order-family}]
For $n=0$, the stated formulas follow from $P_0=\Psi_0=1$,
$D_{-1}=1$, $D_0=1+M$, and $\gamma_0=\overline q/M$.
In the formulas restricted to $q\ne0$, one has $\gamma_0\ne0$.
The minimal order is one since $D\Psi_0=0$.
Fix $n\geq1$.

\medskip
\noindent\emph{The point-mass modification.}
By \eqref{eq:results-base-norm-value} and
\eqref{eq:results-parameters},
\begin{equation}
  \frac{\overline{P_k(1)}}{h_k(q)}=\frac{(q+1)_k}{k!},
  \qquad
  \frac{|P_k(1)|^2}{h_k(q)}=R_k,
  \qquad k\geq0.
  \label{eq:proof-third-order-base-data}
\end{equation}
Thus the reproducing kernel of $\mathcal P_{n-1}$ with respect
to $\nu_q$ satisfies
\begin{equation}
  K_{n-1}(z,1)=\sum_{k=0}^{n-1}\frac{(q+1)_k}{k!}P_k(z),
  \qquad
  1+M K_{n-1}(1,1)=D_{n-1}.
  \label{eq:proof-third-order-kernel-at-one}
\end{equation}
For $p\in\mathcal P_{n-1}$, orthogonality and
\eqref{eq:results-uvarov-measure} give
\[
  \begin{aligned}
    \bigl[p,P_n-\Psi_n\bigr]_{u_{\nu_q}}
      &=M\overline{p(1)}\,\Psi_n(1)\\
      &=M\Psi_n(1)[p,K_{n-1}(\cdot,1)]_{u_{\nu_q}},
  \end{aligned}
\]
where the second equality uses the reproducing property.
Since $P_n-\Psi_n\in\mathcal P_{n-1}$, nondegeneracy on this
space yields $P_n-\Psi_n=M\Psi_n(1)K_{n-1}(\cdot,1)$.
Evaluating at $1$ gives \eqref{eq:results-perturbed-value} and
the Uvarov formula \cite{Uvarov1969}
\begin{equation}
  \Psi_n(z)=P_n(z)-\frac{M P_n(1)}{D_{n-1}}K_{n-1}(z,1).
  \label{eq:proof-third-order-uvarov}
\end{equation}

Let $[z^j]$ denote extraction of the coefficient of $z^j$.
For $0\leq j<n$,
\eqref{eq:results-circular-hypergeometric-polynomials} and
\eqref{eq:proof-third-order-kernel-at-one} give
\begin{equation}
  \begin{aligned}
    [z^j]K_{n-1}(z,1)
      &=\frac{(q+1)_j}{j!}
        \sum_{\ell=0}^{n-j-1}\frac{(\overline q)_\ell}{\ell!}\\
      &=\frac{(q+1)_j(\overline q+1)_{n-j-1}}{j!(n-j-1)!},
  \end{aligned}
  \label{eq:proof-third-order-kernel-coefficients}
\end{equation}
where we used $\sum_{\ell=0}^m(a)_\ell/\ell!=(a+1)_m/m!$.
Taking constant terms in \eqref{eq:proof-third-order-uvarov} and using
$P_n(1)=(d)_n/(q+1)_n$ gives
\[
  \Psi_n(0)
    =\frac{(\overline q+1)_{n-1}}{(q+1)_n}
       \left(\overline q-\frac{MnR_n}{D_{n-1}}\right).
\]
This yields \eqref{eq:results-perturbed-verblunsky} by
\eqref{eq:results-verblunsky}.

Since $P_n-\Psi_n\in\mathcal P_{n-1}$, the orthogonality of
$\Psi_n$ with respect to $\mu_{q,M}$ gives
$[P_n,\Psi_n]_{u_{\mu_{q,M}}}=h_n(q,M)$.
Using \eqref{eq:results-uvarov-measure}, we obtain
\begin{align*}
  (1+M)h_n(q,M)
    &=[P_n,\Psi_n]_{u_{\nu_q}}
      +M\overline{P_n(1)}\,\Psi_n(1)\\
    &=h_n(q)+\frac{M|P_n(1)|^2}{D_{n-1}}\\
    &=h_n(q)\frac{D_n}{D_{n-1}}.
\end{align*}
The second equality uses the orthogonality of $P_n$ with respect
to $\nu_q$ and the value of $\Psi_n(1)$ in
\eqref{eq:results-perturbed-value}. The last equality follows from
\eqref{eq:proof-third-order-base-data} and $D_n-D_{n-1}=MR_n$.
This proves \eqref{eq:results-perturbed-norm}.

\medskip
\noindent\emph{Hypergeometric expansion at $z=1$.}
Put $x=1-z$, $U_n(x)=\Psi_n(1-x)$, and $\beta=\beta_n$.
Binomial convolution in
\eqref{eq:results-circular-hypergeometric-polynomials} gives
\[
  c_k:=[x^k]P_n(1-x)
    =P_n(1)(-1)^k\binom nk\frac{(q+1)_k}{(d)_k},
  \qquad 0\leq k\leq n.
\]
Applying the same convolution to \eqref{eq:proof-third-order-kernel-coefficients}
gives, for $0\leq k<n$,
\[
  [x^k]K_{n-1}(1-x,1)
   =\frac{(-1)^k(q+1)_k}{k!}
       \frac{(d+k+1)_{n-1-k}}{(n-1-k)!}
   =\frac{R_n(n-k)}{P_n(1)(k+d)}c_k.
\]
The last expression is also valid for $k=n$, since the kernel has
degree at most $n-1$. By \eqref{eq:proof-third-order-uvarov},
\[
  [x^k]U_n
    =c_k\left(1-\frac{MR_n(n-k)}{D_{n-1}(k+d)}\right)
    =c_k\,\frac{D_n k+d}{D_{n-1}(k+d)},
  \qquad 0\leq k\leq n,
\]
where $D_n=D_{n-1}+MR_n$ and
$D_{n-1}=1+MnR_n/d$. Using \eqref{eq:results-perturbed-value}
and $\beta=d/D_n$, we obtain
\begin{equation}
  U_n(x)=U_n(0)\sum_{k=0}^n(-1)^k\binom nk v_k x^k,
  \qquad
  v_k=\frac{(q+1)_k}{(d+1)_k}\frac{k+\beta}{\beta}.
  \label{eq:proof-circular-mass-coefficients-at-one}
\end{equation}
This is \eqref{eq:distinct-roots-mixed-hypergeometricC}, since
$(k+\beta)/\beta=(\beta+1)_k/(\beta)_k$. The lower parameters
$d+1$ and $\beta$ are positive for every admissible $q,M$.

\medskip
\noindent\emph{The Euler representation for $q\ne0$.}
For $q\ne0$, comparing \eqref{eq:proof-third-order-kernel-coefficients}
with the coefficients of $P_n$ gives
\begin{equation}
  K_{n-1}(z,1)=\frac{(q+1)_n}{\overline q\,n!}(n-E)P_n(z).
  \label{eq:proof-third-order-kernel-identity}
\end{equation}
Substituting into \eqref{eq:proof-third-order-uvarov} and using
$P_n(1)(q+1)_n/n!=R_n$ and \eqref{eq:results-parameters}, we find
\[
  \Psi_n=P_n-\frac{MR_n}{\overline q\,D_{n-1}}(n-E)P_n
        =\frac{(E+\gamma_n)P_n}{n+\gamma_n}.
\]
This proves \eqref{eq:results-perturbed-polynomials}.
Expanding $P_n$ gives \eqref{eq:results-perturbed-finite-sum}.
For $q\ne0$ in the stated range,
\[
  (1-n-\overline q)_k=(-1)^k(\overline q+n-k)_k\ne0,
  \qquad 0\leq k\leq n.
\]
When $(\gamma_n)_k\ne0$ for $1\leq k\leq n$, substitution of
\[
  \binom nk(\overline q)_{n-k}
    =\frac{(-n)_k(\overline q)_n}{k!(1-n-\overline q)_k},
  \qquad
  k+\gamma_n=\gamma_n\frac{(\gamma_n+1)_k}{(\gamma_n)_k}
\]
into \eqref{eq:results-perturbed-finite-sum} gives
\eqref{eq:results-third-order-hypergeometric}.

\medskip
\noindent\emph{The differential equation.}
Put $p_j=[z^j]P_n(z)$. By
\eqref{eq:results-circular-hypergeometric-polynomials},
\begin{equation}
  k(k-n-\overline q)p_k=(k-1-n)(k+q)p_{k-1},
  \qquad 1\leq k\leq n.
  \label{eq:proof-third-order-base-coefficients}
\end{equation}
It follows that
\begin{equation}
  H_nP_n=0,\qquad
  H_n=E(E-n-\overline q)-z(E-n)(E+q+1).
  \label{eq:proof-third-order-base-euler}
\end{equation}
Indeed, \eqref{eq:proof-third-order-base-coefficients} accounts
for the powers $z^k$ with $1\leq k\leq n$. The constant term
and the coefficient of $z^{n+1}$ in $H_nP_n$ vanish because of
the factors $E$ and $E-n$, respectively.

Let $G_n$ denote the operator in \eqref{eq:results-third-order-euler}.
The commutation rule $f(E)z=zf(E+1)$ for $f\in\mathbb C[t]$
gives the intertwining identity
\begin{equation}
  G_n(E+\gamma_n)=(E+\gamma_n-1)(E+\gamma_n)H_n.
  \label{eq:proof-third-order-intertwining}
\end{equation}
For $q\ne0$, applying \eqref{eq:proof-third-order-intertwining} to
$P_n$ and using \eqref{eq:results-perturbed-polynomials} gives
\[
  (n+\gamma_n)G_n\Psi_n
    =(E+\gamma_n-1)(E+\gamma_n)H_nP_n=0.
\]
Since $n+\gamma_n\ne0$, we have $G_n\Psi_n=0$ for $q\ne0$.
The coefficients of $\Psi_n$ in
\eqref{eq:distinct-roots-mixed-hypergeometricC} and those of $G_n$
are continuous at $q=0$, for fixed $M$ and $n$. In the hypergeometric
formula the denominator parameters are positive at $q=0$, and in
$G_n$ one has $\gamma_n\to-n$. Passing to the limit in $G_n\Psi_n=0$
proves \eqref{eq:results-third-order-euler} also at $q=0$.

Expanding $G_n$ using
\[
  E^2=z^2D^2+zD,\qquad E^3=z^3D^3+3z^2D^2+zD
\]
gives $G_n=zL_n^{(0)}$ with the coefficients in
\eqref{eq:results-third-order-ode}. Multiplication by $z$ is
injective on $\mathbb C[z]$, so the two equations are equivalent
on polynomials. The degree bounds on the coefficients give
$L_n^{(0)}\in\mathcal D_3$, with leading coefficient $z^2(1-z)$.

\medskip
\noindent\emph{Uniqueness.}
Suppose that $\operatorname{Im}q\ne0$. Then
\[
  \operatorname{Im}\gamma_n
    =-\frac{D_{n-1}}{MR_n}\operatorname{Im}q\ne0.
\]
Let $y$ be a nonzero polynomial solution of
\eqref{eq:results-third-order-ode} with leading term $az^j$.
The equation $G_ny=0$ gives
\begin{equation}
  [z^{j+1}](G_ny)=-a(j-n)(j+q+1)(j+\gamma_n+1)=0.
  \label{eq:proof-third-order-solution-coefficients}
\end{equation}
The last two factors are nonzero, so $j=n$. If $y-a\Psi_n$ were
nonzero, it would be a polynomial solution of degree less than $n$.
Hence $y=a\Psi_n$.

\medskip
\noindent\emph{Minimal order in the degree-preserving class.}
The affine change $x=1-z$ preserves $\mathcal D_r$ and the
order of each operator, so we may work with $U_n$.
A nonconstant polynomial has a nonzero annihilator in
$\mathcal D_1$ precisely when it is a scalar multiple of a
power of one linear factor. Indeed, if $a(x)U_n'+bU_n=0$,
with $\deg a\leq1$ and $b$ constant, comparison of multiplicities
forces $a$ to vanish at each zero of $U_n$. Conversely,
$(x-\xi)D_x-n$ annihilates $(x-\xi)^n$, where $D_x=d/dx$.
This gives minimal order one for $n=1$.

Since $U_n(0)\ne0$, $v_0=1$, and each $v_k$ is nonzero,
the binomial theorem shows that $U_n$ is such a power
if and only if the ratios
\[
  \frac{v_{k+1}}{v_k}
    =\frac{(k+q+1)(k+\beta+1)}{(k+d+1)(k+\beta)},
  \qquad 0\leq k<n,
\]
have a common value $\rho$. For $n\geq3$, the polynomial
$(k+q+1)(k+\beta+1)-\rho(k+d+1)(k+\beta)$ then has at least
three distinct zeros and degree at most two. Its quadratic
and linear coefficients give $\rho=1$ and $q+1=d$.
Evaluating the polynomial at $k=-\beta$ gives $\beta=q+1=d$,
which contradicts $0<\beta<d$.

For $n=2$, equality of the two ratios reduces to
\[
  (q+1)(d+2)=(\overline q+1)\beta(\beta+2).
\]
Taking absolute values gives $\beta(\beta+2)=d+2$, and substitution
then gives $q=\overline q$. Since $0<\beta<d$, the equality
requires $d>1$, hence $q>0$. Conversely, for real $q>0$ and
$\beta=\sqrt{d+3}-1$, the two ratios coincide.
For $2\leq n\leq4$, the map
$\mathcal D_2\to\mathcal P_n$, $L\mapsto LU_n$, has a nontrivial
kernel because $\dim\mathcal D_2=6>n+1$. This proves the stated
orders in degrees two through four.

Now fix $n\geq5$ and set $\Theta=xD_x$. Collecting terms
according to how much they lower the degree of a monomial,
we may write any $L\in\mathcal D_2$ as
\[
  L=Q_0(\Theta)+D_xQ_1(\Theta)+aD_x^2,\qquad
  Q_0\in\mathcal P_2,\quad Q_1\in\mathcal P_1,\quad a\in\mathbb C.
\]
If $LU_n=0$, substitution of
\eqref{eq:proof-circular-mass-coefficients-at-one} into
$[x^k](LU_n)=0$ and clearing denominators give
\begin{equation}
  \begin{aligned}
    0={}&(k+\beta)(k+d+1)(k+d+2)Q_0(k)\\
       &+(k+\beta+1)(k-n)(k+q+1)(k+d+2)Q_1(k+1)\\
       &+a(k+\beta+2)(k-n)_2(k+q+1)_2 ,
  \end{aligned}
  \label{eq:proof-circular-mass-quadratic-identity}
\end{equation}
for $k=0,\ldots,n$. The factors $(k-n)$ and $(k-n)_2$
account for the shifted coefficients beyond degree $n$.
The right-hand side has degree at most five, so it vanishes
identically. At $k=-d-2$ the coefficient of $a$ is nonzero,
since $\beta<d$ and
$(-d-2+q+1)_2=(-\overline q-2)(-\overline q-1)\ne0$.
Hence $a=0$. Canceling $k+d+2$ and evaluating at $k=-d-1$
gives $Q_1(-d)=0$, because $\beta-d$ and $-\overline q-1$
are nonzero. Write $Q_1(t)=b(t+d)$. Canceling $k+d+1$ gives
\[
  (k+\beta)Q_0(k)+b(k+\beta+1)(k-n)(k+q+1)=0.
\]
If $\beta\ne q+1$, evaluation at $k=-\beta$ gives $b=0$,
and then $Q_0=0$. Thus the only annihilator in $\mathcal D_2$
is zero. The operator $L_n^{(0)}$ gives minimal order three.

If $\beta=q+1$, cancellation of the common parameter
in \eqref{eq:distinct-roots-mixed-hypergeometricC} gives
\[
  U_n(x)=U_n(0)\,{}_2F_1(-n,q+2;d+1;x).
\]
Its Gauss equation is
\[
  x(1-x)U_n''+\bigl[d+1-(q+3-n)x\bigr]U_n'+n(q+2)U_n=0.
\]
This provides an annihilator of order two in $\mathcal D_2$.
The first-order argument above shows that this order is minimal.

Finally, $\beta_n=q+1$ and $0<\beta_n<d$ imply that $q$ is real
and positive. For such $q$, \eqref{eq:results-parameters} gives
\[
  \beta_n=q+1
  \quad\Longleftrightarrow\quad
  M=\frac{q\,n!}{(q+1)(2q+2)_n}.
\]
For fixed $q,M$, $D_n-D_{n-1}=MR_n>0$, so $\beta_n=d/D_n$
is strictly decreasing. The equality can therefore hold in at
most one degree.
\end{proof}

\section{Proof of the Lebesgue point-mass corollary}
\label{sec:proof_thm:lebesgue-mass-third-order}

\begin{proof}[Proof of Corollary~\ref{thm:lebesgue-mass-third-order}]
Since $\nu_0=m_{\mathbb T}$, \eqref{eq:results-uvarov-measure}
gives \eqref{eq:lebesgue-mass-measure}. For $q=0$, we have
$P_j(z)=z^j$, $h_j(0)=1$, $d=1$, and $R_j=1$ for every $j\geq0$.
Consequently,
\[
  D_{n-1}=1+Mn,\qquad D_n=1+M(n+1),\qquad
  \beta_n=\frac{1}{1+M(n+1)},\qquad \gamma_n=-n .
\]
For $n\geq1$, \eqref{eq:proof-third-order-kernel-at-one} gives
$K_{n-1}(z,1)=\sum_{j=0}^{n-1}z^j$. Substituting into
\eqref{eq:proof-third-order-uvarov} yields
\[
  \Psi_n(z)=z^n-\frac{M}{1+Mn}\sum_{j=0}^{n-1}z^j.
\]
This proves \eqref{eq:lebesgue-mass-polynomials}, including $n=0$
by $\Psi_0=1$ and the empty sum convention.

Setting $q=0$ in \eqref{eq:distinct-roots-mixed-hypergeometricC}
gives \eqref{eq:lebesgue-mass-hypergeometric}, since
$(d)_n/(q+1)_n=1$ and $d+1=2$. The formulas
\eqref{eq:results-perturbed-norm} and \eqref{eq:results-perturbed-value}
specialize to \eqref{eq:lebesgue-mass-norm} and
\eqref{eq:lebesgue-mass-value}, respectively. For $n\geq1$,
$\alpha_{n-1}^{(0,M)}=-\overline{\Psi_n(0)}=\tau_n$ by
\eqref{eq:results-verblunsky}, giving
\eqref{eq:lebesgue-mass-verblunsky}.

For $n\geq1$, substituting $q=0$ and $\gamma_n=-n$ into
\eqref{eq:results-third-order-ode} gives \eqref{eq:lebesgue-mass-ode}.
Put $T=(z-1)D+1$. The identities
\[
  \begin{aligned}
    (E-n)(E-n+1)&=z^2D^2+2(1-n)zD+n(n-1),\\
    DT&=(z-1)D^2+2D,\qquad D^2T=(z-1)D^3+3D^2
  \end{aligned}
\]
give the operator factorization
\begin{equation}
  L_n^{(0)}=-(E-n)(E-n+1)T .
  \label{eq:lebesgue-mass-factorization}
\end{equation}
In particular, $L_n^{(0)}$ at $q=0$ is independent of $M$.

Write $S_{n-1}(z)=\sum_{j=0}^{n-1}z^j$. Because $T$ maps $y$ to
$D((z-1)y)$, it satisfies
\[
  Tz^n=(n+1)z^n-nz^{n-1},\qquad TS_{n-1}=nz^{n-1}.
\]
In particular,
\begin{equation}
  T\Psi_n=(n+1)z^n-n(1+\tau_n)z^{n-1}.
  \label{eq:lebesgue-mass-first-order}
\end{equation}
The polynomial kernel of $(E-n)(E-n+1)$ is
$\operatorname{span}_{\mathbb C}\{z^n,z^{n-1}\}$, since $Ez^j=jz^j$.
The images of $z^n$ and $S_{n-1}$ show that $T$ maps
$\operatorname{span}_{\mathbb C}\{z^n,S_{n-1}\}$ onto that kernel.
For a polynomial of degree $j$, $T$ multiplies its leading coefficient
by $j+1$ and is therefore injective on $\mathbb C[z]$.
By \eqref{eq:lebesgue-mass-factorization},
\[
  \ker_{\mathbb C[z]}L_n^{(0)}
    =\operatorname{span}_{\mathbb C}\{z^n,S_{n-1}\}.
\]
A monic element of degree $n$ has the form $z^n+cS_{n-1}$ and
has value $1+nc$ at $1$. The condition
$1+nc=1/(1+Mn)$ gives $c=-\tau_n$, as asserted.

Finally, $\beta_n<1=q+1$, so \eqref{eq:circular-mass-minimal-order}
gives minimal order three for $n\geq5$. The low-degree assertions of
Theorem~\ref{thm:third-order-family} give order one in degrees
$0$ and $1$ and order two in degrees $2$, $3$, and $4$, since the
degree-two exception requires $q>0$. This proves
\eqref{eq:lebesgue-mass-minimal-order}.
\end{proof}

\section{Proof for three distinct zeros of the leading coefficient}
\label{sec:proof_thm:third-order-distinct-circle-roots}

\begin{proof}[Proof of Theorem~\ref{thm:third-order-distinct-circle-roots}]
\emph{The two point-mass families.}
Set $x=1-z$, $D_x=d/dx$, $\Theta=xD_x$, and
$U_n(x)=\Psi_n^{(q,M)}(1-x)$. Write $\beta=\beta_n$.
For $q\ne0$, equation \eqref{eq:results-perturbed-polynomials}
in the variable $x$ reads
\begin{equation}
  (n+\gamma_n)U_n(x)
    =\bigl((x-1)D_x+\gamma_n\bigr)P_n(1-x).
  \label{eq:distinct-roots-euler-perturbation}
\end{equation}
Binomial convolution in \eqref{eq:results-circular-hypergeometric-polynomials}
gives
\[
  P_n(1-x)=P_n(1)\sum_{k=0}^n v_kx^k,
  \qquad v_k=\frac{(-n)_k(q+1)_k}{(d)_k\,k!}.
\]
With $v_{n+1}=0$, the coefficient of $x^k$ on the right of
\eqref{eq:distinct-roots-euler-perturbation} is
$P_n(1)((k+\gamma_n)v_k-(k+1)v_{k+1})$.
Using $D_{n-1}=1+MnR_n/d$ and $D_n=D_{n-1}+MR_n$, we obtain
\[
  \frac{1}{n+\gamma_n}
  \left(k+\gamma_n-\frac{(k-n)(k+q+1)}{k+d}\right)
     =\frac{D_n k+d}{D_{n-1}(k+d)} .
\]
Since $\beta=d/D_n$, this yields
\begin{equation}
  [x^k]U_n(x)=\frac{P_n(1)}{D_{n-1}}\,
      \frac{(-n)_k(q+1)_k}{(d+1)_k\,k!}\,
      \frac{k+\beta}{\beta},\qquad 0\leq k\leq n.
  \label{eq:distinct-roots-expansion-at-one}
\end{equation}
For $q=0$, \eqref{eq:lebesgue-mass-hypergeometric} gives
\eqref{eq:distinct-roots-expansion-at-one} with $d=1$.
Thus $(k+\beta)/\beta=(\beta+1)_k/(\beta)_k$ gives
\eqref{eq:distinct-roots-mixed-hypergeometric} for both families.

For $n\geq1$, comparison of successive coefficients in
\eqref{eq:distinct-roots-expansion-at-one} gives
\[
 \bigl[\Theta(\Theta+d)(\Theta+\beta-1)
      -x(\Theta-n)(\Theta+q+1)(\Theta+\beta+1)\bigr]U_n=0.
\]
The factor $\Theta=xD_x$ in the first term allows us to cancel
$x$ on the left. Substituting $x=1-z$ and multiplying by $-1$
then gives $L_n^{(1)}$ with the stated coefficients.
Equations \eqref{eq:results-third-order-ode} and
\eqref{eq:lebesgue-mass-ode} give $L_n^{(0)}\Psi_n^{(q,M)}=0$
in their respective cases. Hence $L_{n,c}$ annihilates the same
polynomial. Its leading coefficient is
\[
  (1-c)z^2(1-z)-cz(1-z)^2=z(1-z)(z-c),
\]
and the lower coefficients follow from the same linear combination.
For the rotated measure, the change of variables $z=cw$ in the
orthogonality conditions gives the monic polynomials
$c^n\Psi_n^{(q,M)}(z/c)$. Conjugating $L_{n,1/c}$ by
$f(z)\mapsto f(z/c)$ changes each $A_j(z)D^j$ to $c^jA_j(z/c)D^j$.
The new leading coefficient is $c^3A_{3,1/c}(z/c)=A_{3,c}(z)$.
This conjugation preserves every $\mathcal D_r$ and the differential
order, so rotation also preserves the minimal order.

\medskip
\noindent\emph{Minimal order in case \textup{(i)}.}
Assume $q\ne0$. The change $x=1-z$ preserves $\mathcal D_2$. Grouping terms by
the amount by which they lower the degree of a monomial, each
operator in this class has the form
\[
  L=\sum_{\ell=0}^2D_x^\ell Q_\ell(\Theta),
  \qquad Q_\ell\in\mathcal P_{2-\ell}.
\]
Suppose that $LU_n=0$ and $n\geq5$. Comparing the coefficients
of $x^k$ in this equation using \eqref{eq:distinct-roots-expansion-at-one},
and clearing the denominators, gives
\begin{equation}
  \sum_{\ell=0}^2 Q_\ell(k+\ell)(k+\ell+\beta)
     (k-n)_\ell(k+q+1)_\ell(k+d+1+\ell)_{2-\ell}=0,
  \qquad 0\leq k\leq n .
  \label{eq:distinct-roots-order-two-identity}
\end{equation}
Indeed, $D_x^\ell Q_\ell(\Theta)x^{k+\ell}
=((k+\ell)!/k!)Q_\ell(k+\ell)x^k$, and $(k-n)_\ell=0$ whenever
$0\leq k\leq n<k+\ell$. The left-hand side of
\eqref{eq:distinct-roots-order-two-identity} has degree at most
five in $k$. Its $n+1$ zeros therefore make it identically zero.

At $k=-d-2$ only the term with $\ell=2$ can survive. Its multiplier
of $Q_2$ is $(\beta-d)(-d-2-n)_2(-\overline q-2)_2\ne0$, since
$0<\beta<d$ and $\operatorname{Re}q>-\tfrac12$. Thus $Q_2=0$.
Divide by $k+d+2$ and evaluate at $k=-d-1$. This gives
$Q_1(-d)=0$, since the multiplier
$(\beta-d)(-d-1-n)(-\overline q-1)$ is nonzero.
Write $Q_1(t)=a(t+d)$. After cancelling $k+d+1$, the identity becomes
\[
  (k+\beta)Q_0(k)+a(k+1+\beta)(k-n)(k+q+1)=0 .
\]
If $\beta\ne q+1$, evaluation at $k=-\beta$ gives $a=0$ and
then $Q_0=0$. Hence $L=0$, proving the lower bound for each such $n$.

If $\beta=q+1$, then $Q_0(t)=-a(t+\beta+1)(t-n)$, so every
annihilator in $\mathcal D_2$ is a scalar multiple of
\[
  D_x(\Theta+d)-(\Theta-n)(\Theta+q+2).
\]
It annihilates $U_n$, since cancelling the common parameter
$\beta=q+1$ in \eqref{eq:distinct-roots-mixed-hypergeometric}
gives a nonzero multiple of \({}_2F_1(-n,q+2;d+1;x)\), which
satisfies this Gauss equation. The coefficient of $D_x^2$ is
$x(1-x)$, so the minimal order is exactly two. Since $D_n$ increases strictly
with $n$, $\beta_n=d/D_n$ decreases strictly. Moreover,
$q+1=\beta_n$ implies that $q$ is real and $q+1<d=2q+1$,
so $q>0$. For such $q$, the exceptional mass is
$M=q\,n!/((q+1)(2q+2)_n)$ by \eqref{eq:results-parameters}.
Finally, if $n\leq4$, the linear map
$L\mapsto LU_n$ from $\mathcal D_2$ to $\mathcal P_n$ has a
nonzero kernel because $6>n+1$. This proves the stated
equivalence for all degrees.

\medskip
\noindent\emph{The quadratic pullback.}
The map $z\mapsto z^2$ preserves normalized Lebesgue measure.
It follows that $\sigma_q$ is a probability measure invariant
under $z\mapsto-z$, and its pushforward under $z\mapsto z^2$
is $\nu_q$. Put $n=2m+\varepsilon$ and
$\Phi_n(z)=z^\varepsilon P_m^{(q)}(z^2)$. This polynomial is monic.
In its orthogonality conditions the integral against $z^{-j}$
vanishes by symmetry if $j$ and $\varepsilon$ have opposite
parities. For $j=2k+\varepsilon<n$ it equals
$\int_{\mathbb T}w^{-k}P_m^{(q)}(w)\,d\nu_q(w)=0$.
This proves \eqref{eq:distinct-roots-pullback-polynomials}.

In the base Euler equation \eqref{eq:proof-third-order-base-euler}
of index $m$, which also holds for $P_0=1$, the substitution
$w=z^2$ and the factor $z^\varepsilon$ replace $wD_w$ by
$(E-\varepsilon)/2$ on $\Phi_n$. Hence
\[
  \bigl[(E-\varepsilon)(E-n-2\overline q)
     -z^2(E-n)(E+2q+2-\varepsilon)\bigr]\Phi_n=0 .
\]
Multiply on the left by $E-1+\varepsilon$. Since
$(E-1+\varepsilon)(E-\varepsilon)=z^2D^2$ and
$(E-1+\varepsilon)z^2=z^2(E+1+\varepsilon)$, cancellation
of $z^2$ gives
\[
  \bigl[D^2(E-n-2\overline q)
    -(E+1+\varepsilon)(E-n)(E+2q+2-\varepsilon)\bigr]\Phi_n=0 .
\]
Expanding yields \eqref{eq:distinct-roots-pullback-ode}.

\medskip
\noindent\emph{Minimal order for the pullback.}
Write $\Phi_n(z)=\sum_{k=0}^m a_k z^{2k+\varepsilon}$.
All $a_k$ are nonzero by \eqref{eq:results-circular-hypergeometric-polynomials}
and $q\ne0$. First assume $m\geq3$ and let
\[
  L=p(E)+D h(E)+A D^2,\qquad
  p\in\mathcal P_2,\quad h\in\mathcal P_1,\quad A\in\mathbb C,
\]
be any operator in $\mathcal D_2$ annihilating $\Phi_n$.
Only $D h(E)$ reverses parity. For each positive exponent
$j=2k+\varepsilon$, the coefficient of $z^{j-1}$ in
$D h(E)\Phi_n$ is $j h(j)a_k$. Thus $h$ vanishes at two or
more distinct exponents, so $h=0$.

The coefficient of $z^n$ gives $p(n)=0$. We may therefore write
\[
  p(2k+\varepsilon)=(k-m)b(k),\qquad b\in\mathcal P_1 .
\]
For $0\leq k<m$, the coefficient of $z^{2k+\varepsilon}$ in
$L\Phi_n$ gives
\[
  p(2k+\varepsilon)a_k
    +A(2k+2+\varepsilon)(2k+1+\varepsilon)a_{k+1}=0 .
\]
By \eqref{eq:results-circular-hypergeometric-polynomials},
\[
  \frac{a_{k+1}}{a_k}
     =\frac{(k-m)(k+q+1)}{(k+1)(k+1-m-\overline q)} .
\]
Dividing by $(k-m)a_k$ and clearing the denominator yields
\begin{equation}
  b(k)(k+1-m-\overline q)
       +4A(k+\varepsilon+\tfrac12)(k+q+1)=0.
  \label{eq:distinct-roots-pullback-minimality}
\end{equation}
The left-hand side has degree at most two and vanishes at
$0,\ldots,m-1$. Since $m\geq3$, it vanishes identically.
At $k=m+\overline q-1$, this gives
\[
  4A(m+\overline q+\varepsilon-\tfrac12)(m+2\operatorname{Re}q)=0 .
\]
Both factors multiplying $4A$ have positive real part. Thus
$A=0$, and \eqref{eq:distinct-roots-pullback-minimality} gives
$b=0$ and $p=0$. This rules out every nonzero operator in
$\mathcal D_2$ in both parities.

For $m\leq2$, the four independent operators $I,E,E^2,D^2$ send
$\Phi_n$ into the span of $z^{2k+\varepsilon}$ for $0\leq k\leq m$.
Its dimension is $m+1\leq3$, so a nonzero linear combination
annihilates $\Phi_n$. For $m=1,2$, choose a root $w$ of
$P_m^{(q)}$. Since $P_m^{(q)}(0)\ne0$, the two square roots of
$w$ are distinct zeros of $\Phi_n$. If $(a(z)D+b_0)\Phi_n=0$
with $\deg a\leq1$ and $b_0\in\mathbb C$, comparison of
multiplicities forces $a$ to vanish at each of these zeros.
Hence $a=0$ and then $b_0=0$, proving that the minimal order is
two. For $m=0$, the polynomials are $1$ and $z$, annihilated
by $D$ and $E-1$, respectively.
\end{proof}

 \section*{Declaration of AI Use}

The ideas underlying the differential equivalence of the Hessenberg
and CMV formulations of Bochner's problem on the unit circle and the
construction of the three third-order families originated with the
author. The author used ChatGPT (OpenAI, GPT-6.2) to explore proof
strategies  and check parts of the differential-operator
calculations and minimal-order arguments, and draft and revise parts
of the manuscript. The author reviewed and edited the AI-assisted
material, independently verified the mathematical arguments, and
takes full responsibility for the results and the final manuscript.

\bibliographystyle{amsplain}
\bibliography{higher_order_opuc_floquet_references}

\end{document}